\documentclass[sn-mathphys-num]{sn-jnl}

\usepackage{graphicx}%
\usepackage{multirow}%
\usepackage{amsmath,amssymb,amsfonts}%
\usepackage{amsthm}%
\usepackage{mathrsfs}%
\usepackage[title]{appendix}%
\usepackage{xcolor}%
\usepackage{textcomp}%
\usepackage{manyfoot}%
\usepackage{booktabs}%
\usepackage{algorithm}%
\usepackage{algorithmicx}%
\usepackage{algpseudocode}%
\usepackage{listings}%
\usepackage[utf8]{inputenc}
\usepackage[T1]{fontenc}
\theoremstyle{thmstyleone}%
\newtheorem{theorem}{Theorem}

\theoremstyle{thmstyletwo}%
\newtheorem{lemma}{Lemma}
\theoremstyle{thmstylethree}%
\newtheorem{definition}{Definition}%

\begin{document}

\title[Exposed points and supporting functionals in Orlicz--Lorentz spaces]{Exposed points and supporting functionals in Orlicz--Lorentz spaces}


\author*[1]{\fnm{Di} \sur{Wang}}\email{wangd267@mail2.sysu.edu.cn}


\affil[1]{\orgdiv{School of Mathematics}, \orgname{Sun Yat-sen University}, \orgaddress{\city{Guangzhou}, \postcode{510275}, \country{China}}}




\abstract{

In this paper, we give the characterizations of exposed points in Orlicz--Lorentz function spaces $\Lambda_{\varphi,\omega}$ generated by an N-function $\varphi$ and a non--increasing weight function $\omega$ equipped with Luxemburg norm and Orlicz norm,
without assuming $\omega$ is strictly decreasing.
Furthermore, we provide necessary and sufficient conditions for a functional in the dual space to attain its norm at $x \in \Lambda_{\varphi,\omega}$ without assuming that $\varphi$ is an $N$-function. The supporting functionals of $x \in \Lambda_{\varphi,\omega}$ are also characterized.
}

\keywords{Orlicz-Lorentz function space, Exposed point, Supporting functional}


\pacs[MSC Classification]{46E30, 46A80, 46B20}

\maketitle

\section{Introduction}\label{sec1}

Suppose $C$ is a non-empty convex subset of a Banach space $X$.
Let $Grad(x)$ denote the set of supporting functionals at $x$, that is, $Grad(x)=\{f\in S(X^{*}): f(x)=\|x\|\}$, where $S(X^{*})$ denotes the unit sphere of $X^{*}$ and $X^{*}$ denotes the dual space of $X$.
A point $x\in C$ is said to be an exposed point of $C$ if there exists $f\in X^{*}$ such that $f(x)>f(y)$ for all $y\in C$ with $y\neq x$.
In this case, $f$ is called an exposing functional for $C$ at $x$.
In particular, when $C=B(X)$, the exposing functional $f$ can be chosen from $Grad(x)$.

Let $L_0=L_0(R^+)$ denote the space of all
real-valued Lebesgue measurable functions on $R^+$
that are finite almost everywhere, with functions
identified if they are equal almost everywhere.
For $f\in L_{0}$, its non-increasing rearrangement $f^*$ is defined by
$$
f^*(t):=\inf\{\lambda >0 : \mu_{f}(\lambda)\leq t \}, \; t>0,
$$
where $\mu_{f}$ is the distribution function of $f$, defined by
$$
\mu_{f}(t):=\mu(\{s \in R^{+} : |f(s)|>t\}), \; t>0.
$$

A function $\sigma:(0,r)\rightarrow (0,r)$ $(r\leq \infty)$ is called a measure-preserving transformation \cite{Bennett1953,Brudnyi19882009} if, for every measurable set $E\subset (0,r)$, $\sigma^{-1}(E)$ is measurable and $\mu(\sigma^{-1}(E))=\mu(E)$.
It was shown in \cite[Corollary 7.6]{Bennett1953} that for a resonant measure space $(R,\mu)$ and a non-negative $\mu$-measurable function $f$ on $R$ satisfying $\lim_{t\rightarrow\infty}f^{*}(t)=0$, there exists a measure-preserving transformation $\sigma$ from the support of $f$ onto the support of $f^{*}$ such that $f=f^{*}\circ\sigma$ $\mu$-a.e. on the support of $f$.
More results about measure-preserving transformations can be found in \cite{Bennett1953,Ryff1970449}.

If a function $\omega:(0,\infty)\rightarrow(0,\infty)$ is non-increasing, locally integrable with respect to Lebesgue measure $\mu$, and satisfies
$\int_{0}^{\infty}\omega(t)dt=\infty$, then $\omega$ is called a weight function.
The Lorentz space $\Lambda_{\omega}$ is defined as
\begin{equation*}
\Lambda_{\omega}=\left\{f\in L_{0}:\|f\|_{\Lambda_{\omega}}=\int_{R^{+}}f^{*}(t)\omega(t)dt=\int_{R^{+}}f^{*}(t)dW<\infty\right\},
\end{equation*}
and the Marcinkiewicz space $M_{W}$ is defined as
\begin{equation*}
M_{W}=\left\{f\in L^{0}:\|f\|_{M_{W}}=\sup_{\alpha>0}\frac{\int_{0}^{\alpha}f^{*}(t)dt}{W(\alpha)}<\infty\right\},
\end{equation*}
where $W(t):=\int_{0}^{t}\omega(s)ds$, $t\geq0$.
The two spaces are K\"{o}the dual to each other \cite{Kaminska2014229}.

For $f\in L_{0}$ and $g\in L_{0}$, if $\int_{0}^{t}f^{*}(s)ds\leq\int_{0}^{t}g^{*}(s)ds$ for $t>0$, then we say $f$ is submajorized by $g$, and we denote this by $f\prec g$.
Obviously $\|f\|_{M_{W}}\leq 1$ whenever $f\prec \omega$.
Two measurable functions $f$ and $g$ are said to be
equimeasurable, denoted by $f\sim g$, if
\begin{equation*}
\mu\{t\in R^+:|f(t)|>\lambda\}
=
\mu\{t\in R^+:|g(t)|>\lambda\}
\end{equation*}
for every $\lambda>0$.
Equivalently, $f^*(t)=g^*(t)$ for almost every $t\in R^+$.

A function $\varphi:[0, \infty]\rightarrow [0, \infty]$ is an Orlicz function(\cite{Chen1996}) if $\varphi$ is convex, $\varphi(0)=0$ and $\varphi(t)>0$ for all $t>0$. For any Orlicz function $\varphi$, its complementary function $\psi$ in the sense of Young is defined by the formula
$$
\psi(t)=\sup_{s>0}\{| st | -\varphi(s)\}
$$
where $t\geq0$. 

An Orlicz function $\varphi$ is called an $N$-function if
\[
\lim_{u\to0^+}\frac{\varphi(u)}{u}=0
\quad\text{and}\quad
\lim_{u\to\infty}\frac{\varphi(u)}{u}=\infty.
\]

We recall that an Orlicz function $\varphi$ satisfies the $\Delta_{2}$-condition($\varphi\in\Delta_{2}$) if there exist $C>0$ such that $\varphi(2t)\leq C\varphi(t)$ for all $t>0$.

For $p(s)$ and $q(t)$ we denote the right-derivative of $\varphi$ and $\psi$, respectively. Both $p(s)$ and $q(t)$ are non-decreasing and satisfy:
$$
\varphi(u)=\int_{0}^{u}p(t)dt, \quad \psi(v)=\int_{0}^{v}q(s)ds,\; \quad u\geq0, v\geq0.
$$
$\varphi$ and $\psi$ satisfy Young Inequality:
$$
uv \leq \varphi(u)+ \psi(v), \quad u\geq0, v\geq0,
$$
and the equation $uv=\varphi(u)+\psi(v)$ hold whenever $u\in [q_{-}(v)sign\:v,\;q(v)sign\:v]$ or $v\in [p_{-}(u)sign\: u,\; p(u)sign\: u]$, where $p_{-}(t)=sup\{p(s): 0\leq s <t\}$, $q_{-}(t)=sup\{q(s): 0\leq s <t\}$, and $p_{-}(0)=q_{-}(0)=0$.
For Orlicz function $\varphi$, if $\varphi(t)$ is affine on the interval $[a,b]$, and it is not affine on either $[a-\varepsilon, b]$ or $[a, b+\varepsilon]$ for any $\varepsilon>0$. The interval $(a,b)$ is called an affine interval of $\varphi$, denoted by $AI[a,b]$.
Define
\begin{align*}
	A^{\prime}&=\{a_{i}: AI(a_{i}, b_{i})\: \text{with}\: p_{-}(a_{i})=p(a_{i})\}.\\
	B^{\prime}&=\{b_{i}: AI(a_{i}, b_{i})\:\text{with}\: p_{-}(b_{i})=p(b_{i})\}.\\
	       A\:&=\{a_{i}: AI(a_{i}, b_{i})\:\text{with}\: p_{-}(a_{i})<p(a_{i})\}.\\
	       B\:&=\{b_{i}: AI(a_{i}, b_{i})\:\text{with}\: p_{-}(b_{i})<p(b_{i})\}.
\end{align*}
Let $\varphi$ be an Orlicz function. By $S$ we denoted the strict convex point of $\varphi$, that is
\begin{equation*}
		S=\left\{t\in R^{+}: \varphi(t) < \frac{\varphi(u) + \varphi(v)}{2} \text{ for all } u, v \in \mathbb{R}^+ \text{ with } u \neq v \text{ and } t = \frac{u+v}{2}\right\}. 
\end{equation*}
Let $\{[a_{i}, b_{i}]\}_{i\in N}$ be the set of all AIs of $\varphi$. Obviously, $S=R^{+}\backslash \cup_{i\in N}(a_{i}, b_{i})$.
By $S^{\prime}$ we denoted $R^{+}\backslash S$.

If $\omega(t)$ is a constant in an interval $A$, and for any interval $B$ such that $ A\subsetneqq B$, $\omega(t)$ is not a constant when $t\in B$. Then $A$ is called a maximal constant interval of $\omega$. $L(\omega)$ is the set composed of the maximal constant intervals.

For decreasing weight function $\omega$,
let $W(a,b)=\int_{a}^{b}\omega(t)dt$.
For arbitrary $f\in  L_{0}$, let $R(a_{1}, b_{1})=\frac{F(a_{1}, b_{1})}{W(a_{1}, b_{1})}=\frac{\int_{a_{1}}^{b_{1}}f(t)dt}{\int_{a_{1}}^{b_{1}}\omega(t)dt}$.
\begin{definition}[\cite{Halperin195305}]\label{def:level_interval}
If for every $s\in (a_{1}, b_{1})$, $W(a_{1}, s)=\int_{a_{1}}^{s}\omega(t)dt>0$ and $R(a_{1},s)\leq R(a_{1}, b_{1})$, then $(a_{1}, b_{1})$ is called a level interval of $f$ with respect to $\omega$. If the level interval is not contained in a larger one, it is called a maximal level interval.
\end{definition}
The maximal level intervals are non-overlapping and countable.
We will introduce the definitions of the level function and inverse level function.
\begin{definition}\label{def:level_and_inverse_level_functions}
\cite[Definition 3.2]{Halperin195305}, \cite[Definition 4.2]{Kaminska2014229}, and \cite[Definition 2.7]{Foralewski2016}.
The level function of $f$ with respect to $\omega$ is denoted by $f^{0}$, and $f^{0}$ is defined by
\begin{equation*}
f^{0}(t)=\left\{
\begin{aligned}
&R(a_{n},b_{n})\omega(t), \quad t\in (a_{n}, b_{n}),\\
&f(t), \qquad\qquad\quad \text{otherwise}.
\end{aligned}
\right.
\end{equation*}
The inverse level function of $\omega$ with respect to $f$ is defined by
\begin{equation*}
\omega^{f}(t) =
\left\{
\begin{aligned}
&\frac{f(t)}{R(a_{n}, b_{n})}, \quad t\in (a_{n}, b_{n}),\\
&\omega(t), \qquad\qquad \text{otherwise}.
\end{aligned}
\right.
\end{equation*}
Here $(a_{n}, b_{n})$ is an enumeration of all maximal level intervals of $f$ with respect to $\omega$, and $R(a_{n}, b_{n})=\frac{F(a_{n}, b_{n})}{W(a_{n}, b_{n})}$.
\end{definition}
More results about level functions can be found in \cite{Foralewski2016}.
For $f\in\Lambda_{\varphi, \omega}$, its modular $\rho_{\varphi, \omega}$ is defined by
$$
\rho_{\varphi, \omega}(f)=\int_{0}^{\infty}\varphi(f^*(t))\omega(t)dt.
$$
The Orlicz-Lorentz function space is defined by
$$
\Lambda_{\varphi, \omega}=\{f\in L_{0}: \rho_{\varphi, \omega}(\lambda f)=\int_{0}^{\infty}\varphi(\lambda f^*(t))\omega(t)dt < \infty \text{ for some } \lambda >0\}.
$$
$\Lambda_{\varphi, \omega}$ becomes a Banach space under the Luxemburg norm or the Orlicz norm \cite{Kaminska199029,Foralewski2023}. The Luxemburg norm is defined by
$$
\|f\|=\|f\|_{\varphi, \omega}=\inf\{\lambda>0: \rho_{\varphi, \omega}(\frac{f}{\lambda})\leq 1\},
$$
and the Orlicz norm is defined by
$$
\|f\|^{o}=\|f\|_{\varphi, \omega}^{o}=\sup_{\rho_{\psi, \omega}(g)\leq 1}\int_{0}^{\infty}f^*(t)g^*(t)\omega(t)dt.
$$
Besides, the Orlicz norm can be written in Amemiya form \cite[Theorem 3.1]{Foralewski2023}, that is,
\begin{equation}
\|f\|_{\varphi, \omega}^{o}=\inf_{k>0}{\frac{1}{k}\left(1+\rho_{\varphi, \omega}(kf)\right)}
\end{equation}
for every $f\in \Lambda_{\varphi, \omega}^{o}$.
Let $E_{\varphi, \omega}$ denote the subspace of $\Lambda_{\varphi, \omega}$ defined by
$$
E_{\varphi, \omega}=\{f\in L_{0}: \rho_{\varphi, \omega}(\lambda f)=\int_{0}^{\infty}\varphi(\lambda f^*(t))\omega(t)dt < \infty \text{ for all } \lambda >0\}.
$$
For arbitrary $f\in \Lambda_{\varphi, \omega}$, $\theta(f)$ is defined as follows:
\begin{equation}
\theta(f)=\inf\left\{\lambda>0: \rho_{\varphi, \omega}(\frac{f}{\lambda})<\infty\right\}.
\end{equation}

Now we will introduce a class of spaces $\mathcal{M}_{\varphi, \omega}$ that are discussed in detail in \cite{Kaminska2014229}.
For an arbitrary Orlicz function $\varphi$ and a decreasing weight $\omega$, the modular $P_{\varphi, \omega}$ is defined by
\begin{equation*}
P_{\varphi, \omega}(f)=\inf\left\{\int_{R^{+}}\varphi(\frac{f^{*}(t)}{|g(t)|})dt:  \ g\prec\omega
\right\},
\end{equation*}
and the space $\mathcal{M}_{\varphi, \omega}$ is defined by
\begin{equation*}
\mathcal{M}_{\varphi,\omega}=\{
f\in L_{0}: P_{\varphi, \omega}(\lambda f)<\infty \text{ for some } \lambda >0
\}.
\end{equation*}
Let $\mathcal{M}_{\varphi, \omega}=(\mathcal{M}_{\varphi, \omega}, \|\cdot\|_{\mathcal{M}_{\varphi, \omega}})$ and $\mathcal{M}_{\varphi, \omega}^{o}=(\mathcal{M}_{\varphi, \omega}, \|\cdot\|_{\mathcal{M}_{\varphi, \omega}}^{o})$, where $\|\cdot\|_{\mathcal{M}_{\varphi, \omega}}$ and $\|\cdot\|_{\mathcal{M}_{\varphi, \omega}}^{o}$ are defined by
\begin{align}
\|f\|_{\mathcal{M}_{\psi, \omega}}^{o}
&=\inf_{k>0}\left\{ \frac{1}{k}\left(P_{\psi, \omega}(kf)+1\right)\right\},\\
\|f\|_{\mathcal{M}_{\psi, \omega}}
&=\inf\left\{\lambda>0: \ P_{\psi, \omega}\left(\frac{f}{\lambda}\right)\leq 1\right\}.
\end{align}
In this paper, let $\Lambda_{\varphi, \omega}=(\Lambda_{\varphi, \omega}, \|\cdot\|_{\varphi, \omega})$ and $\Lambda_{\varphi, \omega}^{o}=(\Lambda_{\varphi, \omega}, \|\cdot\|_{\varphi, \omega}^{o})$.

In Section \ref{Auxiliary}, we will introduce some basic properties of $\Lambda_{\varphi, \omega}$ and its dual, as well as results about non-increasing rearrangements. Section \ref{MainResult} contains the main results of this article.

In Subsection \ref{Normexpression}, we give the expression of the norm $\|v\|_{\mathcal{M}_{\varphi, \omega}}^{o}$ according to whether the set $K_{\mathcal{M}}(v)$ is empty. Necessary and sufficient conditions are presented in Subsection \ref{Supportingfunctional} for a functional $f=L_{v}+s\in(\Lambda_{\varphi, \omega})^{*}$ to attain its norm at $x\in\Lambda_{\varphi, \omega}$ without assuming that $\varphi$ is an $N$-function. The supporting functionals are also characterized. In Subsection \ref{Exposed}, the exposed points in Orlicz-Lorentz spaces are characterized.
\section{Auxiliary results}\label{Auxiliary}
In this section, we will introduce some auxiliary results about
the properties of Orlicz-Lorentz spaces and their dual spaces,
as well as results that will be used in the proofs of the main theorems.

\begin{lemma}\label{lem:kothe_duals}
For an arbitrary Orlicz function $\varphi$ and a decreasing weight $\omega$, we have:

(1) By \cite[Theorem 8.10]{2019abstractlorentz}, the K\"{o}the duals of the Orlicz-Lorentz spaces $\Lambda_{\varphi,\omega}$ and $\Lambda_{\varphi,\omega}^{o}$ are expressed as
\begin{align*}
\Lambda_{\varphi,\omega}^{\prime}
=(\Lambda_{\varphi,\omega},\|\cdot\|_{\varphi,\omega})^{\prime}
&=(\mathcal{M}_{\psi,\omega},\|\cdot\|_{\mathcal{M}_{\psi,\omega}}^{o}),\\
(\Lambda_{\varphi,\omega}^{o})^{\prime}
=(\Lambda_{\varphi,\omega},\|\cdot\|_{\varphi,\omega}^{o})^{\prime}
&=(\mathcal{M}_{\psi,\omega},\|\cdot\|_{\mathcal{M}_{\psi,\omega}})
\end{align*}
with equality of the corresponding norms.

(2) By \cite[Theorem 2.2]{Kaminska2014229}, if $\varphi\in\Delta_{2}$ and $\int_{0}^{\infty}\omega(t)dt=W(\infty)=\infty$, then the dual spaces $(\Lambda_{\varphi,\omega})^{*}$ and $(\Lambda_{\varphi,\omega}^{o})^{*}$ are isometrically isomorphic to their corresponding K\"{o}the dual spaces. For any functional $\Phi\in(\Lambda_{\varphi,\omega})^{*}$ (resp., $\Phi\in(\Lambda_{\varphi,\omega}^{o})^{*}$), there exists $v\in\mathcal{M}_{\psi,\omega}$ such that
$$
\Phi(f)=L_{v}(f)=\int_{0}^{\infty}f(t)v(t)dt,\quad f\in\Lambda_{\varphi,\omega},
$$
and
$$
\|\Phi\|_{(\Lambda_{\varphi,\omega})^{*}}
=\|v\|_{\mathcal{M}_{\psi,\omega}}^{o}
\quad
(\text{resp., }
\|\Phi\|_{(\Lambda_{\varphi,\omega}^{o})^{*}}
=\|v\|_{\mathcal{M}_{\psi,\omega}}).
$$
\end{lemma}

It is worth noting that (2) was established for $N$-functions in \cite[Theorem 2.2]{Kaminska2014229}. In fact, as long as the space is order continuous, its dual and K\"{o}the dual are isometrically isomorphic. Therefore, the conclusion holds for arbitrary $\varphi\in\Delta_{2}$.

\begin{lemma}\label{lem:delta_two_characterizations}\cite[Theorem 2.5]{Kaminska199029}
Let $\varphi$ be an arbitrary Orlicz function and $\omega$ be a decreasing weight.
The following conditions are equivalent:\\
(1) $\varphi\in\Delta_{2}$;\\
(2) For every $\varepsilon>0$, there exists $\delta>0$ such that $\rho_{\varphi,\omega}(f)\geq1-\varepsilon$ whenever $\|f\|_{\varphi,\omega}\geq1-\delta$;\\
(3) $\rho_{\varphi,\omega}(f)=1$ if and only if $\|f\|_{\varphi,\omega}=1$;\\
(4) $\rho_{\varphi,\omega}(f_{n})\rightarrow0$ if and only if $\|f_{n}\|_{\varphi,\omega}\rightarrow0$ as $n\rightarrow\infty$.
\end{lemma}

For $f\in\Lambda_{\varphi,\omega}^{o}$, define
\begin{align*}
k^{*}&=k^{*}(f)=\inf\{k>0:\rho_{\psi,\omega}(p(kf^*))\geq1\},\\
k^{**}&=k^{**}(f)=\sup\{k>0:\rho_{\psi,\omega}(p(kf^*))\leq1\},\\
K(f)&=[k^{*}(f),k^{**}(f)].
\end{align*}

\begin{lemma}\label{lem:amemiya_minimizers}\cite[Theorems 3.1 and 3.2]{Foralewski2023}
Let $\varphi$ be an arbitrary Orlicz function and $\omega$ be a decreasing weight. Assume that $f\in\Lambda_{\varphi,\omega}^{o}$ and $K(f)\neq\emptyset$.
Then
$$
\|f\|_{\varphi,\omega}^{o}
=\frac{1}{k}\left(1+\rho_{\varphi,\omega}(kf)\right)
$$
if and only if $k\in K(f)$.
\end{lemma}

\begin{lemma}\label{lem:orlicz_dual_norm_criterion}\cite[Theorem 2.8]{Wang2024}
Let $\varphi$ be an arbitrary Orlicz function and $\omega$ be a decreasing weight.
For arbitrary $f\in\mathcal{M}_{\varphi,\omega}^{o}$,
if there exists $k>0$ such that
$$
\int_{R^{+}}
\psi\left(p\left(\frac{kf^{*}(t)}{\omega^{f^{*}}(t)}\right)\right)
\omega^{f^{*}}(t)dt=1,
$$
then
$$
\|f\|_{\mathcal{M}_{\varphi,\omega}}^{o}
=\frac{1}{k}\left(1+P_{\varphi,\omega}(kf)\right).
$$
\end{lemma}

The results in \cite{Wang2024} were originally stated for $N$-functions, but their proofs remain valid for general convex Orlicz functions, since the proof is similar when $K_{\mathcal{M}}(f)\neq\emptyset$.

\begin{lemma}\label{lem:unique_dual_decomposition}\cite[Theorem 9, p. 36]{kan1982}
For arbitrary $f\in(\Lambda_{\varphi,\omega}^{o})^{*}$, $f$ has a unique decomposition
$$
f=L_{g}+s,\quad g\in\mathcal{M}_{\psi,\omega},\quad s\in F,
$$
where $s$ is singular and $F$ denotes the space of singular functionals.
\end{lemma}

\begin{lemma}\label{lem:singular_functional_existence}\cite[Theorem 2.48]{Chen1996}
For $x\in\Lambda_{\varphi,\omega}$ satisfying $\theta(x)\neq0$, there exist two singular functionals $s_{1}$ and $s_{2}$ such that $s_{1}\neq s_{2}$ and $s_{1}(x)=s_{2}(x)=\theta(x)$.
\end{lemma}

For $f\in(\Lambda_{\varphi,\omega})^{*}$, let $\|\cdot\|=\|\cdot\|_{(\Lambda_{\varphi,\omega}^{o})^{*}}$ and $\|\cdot\|^{o}=\|\cdot\|_{(\Lambda_{\varphi,\omega})^{*}}$.

\begin{lemma}\label{lem:singular_norm_equality}\cite[Corollary 1.49]{Chen1996}
$\|f\|=\|f\|^{o}$ if and only if $f\in F$.
\end{lemma}

\begin{lemma}\label{lem:dual_norm_decomposition}\cite[Lemma 2.22]{Wang2024}
For arbitrary $f\in(\Lambda_{\varphi,\omega})^{*}$, $f=L_{v}+s$, we have
$$
\|f\|=\|v\|_{\mathcal{M}_{\psi,\omega}}+\|s\|,
\qquad
\|f\|^{o}=\|v\|_{\mathcal{M}_{\psi,\omega}}^{o}+\|s\|^{o}.
$$
\end{lemma}

\begin{lemma}\label{lem:distance_to_order_continuous_part}\cite[Theorems 1.43 and 1.44]{Chen1996}, \cite[Theorem 2.21]{Wang2024}
For any $f\in\Lambda_{\varphi,\omega}$, $d(f)=d^{o}(f)=\theta(f)$, where
$$
d(f)=\inf\{\|f-f_{e}\|_{\varphi,\omega}:f_{e}\in E_{\varphi,\omega}\};
\quad
d^{o}(f)=\inf\{\|f-f_{e}\|_{\varphi,\omega}^{o}:f_{e}\in E_{\varphi,\omega}\}.
$$
\end{lemma}

\begin{lemma}\cite[Chapter 2, Proposition 1.7]{Bennett1953}
\label{converge}
For $f\in L_{0}$ and $f_{n}\in L_{0}$, we have
\begin{equation*}
|f|\leq\liminf_{n\rightarrow\infty}|f_{n}|
\quad\mu\text{-a.e.}
\Rightarrow
f^{*}\leq\liminf_{n\rightarrow\infty}f_{n}^{*}.
\end{equation*}
In particular,
$$
|f_{n}|\uparrow|f|\quad\mu\text{-a.e.}
\Rightarrow
f^{*}\leq\liminf_{n\rightarrow\infty}f_{n}^{*}.
$$
\end{lemma}

\begin{lemma}\label{lem:linear_growth_amemiya_formula}
Assume $\Lambda_{\varphi,\omega}^{o}$ is an Orlicz-Lorentz space, assume that $\lim_{u\rightarrow\infty}\frac{\varphi(u)}{u}=B<\infty$ and let $f\in\Lambda_{\varphi,\omega}^{o}\backslash\{0\}$.
If $\psi(B)\int_{0}^{\mu(\operatorname{supp}f)}\omega(t)dt\leq1$, then $k^{**}=\infty$ and
\begin{equation*}
\|f\|_{\varphi,\omega}^{o}
=B\int_{0}^{\infty}f^{*}(t)\omega(t)dt
=B\|f\|_{\Lambda_{\omega}}.
\end{equation*}
\end{lemma}

\begin{lemma}[Hardy--Littlewood inequality]\label{lem:hardy_littlewood}
\cite[Theorem 2.24]{Wang2024}
Let $x,v\in L_0(R^+)$. Then
\begin{equation}\label{eq:hardy_littlewood}
\int_{R^+}|x(t)v(t)|\,dt
\leq \int_{R^+}x^*(t)v^*(t)\,dt.
\end{equation}
In particular,
\[
\int_{R^+}x(t)v(t)\,dt
\leq \int_{R^+}x^*(t)v^*(t)\,dt.
\]
\end{lemma}

\begin{lemma}\label{lem:correlated}
	Let $(T,\Sigma,\mu)$ be a $\sigma$-finite
	measure space and let $f$ and $g$ be
	nonnegative equimeasurable measurable functions
	on $T$ satisfying
	\[
	\mu\{t\in T:f(t)>\lambda\}<\infty
	\quad\text{for every }\lambda>0.
	\]
	If
	\[
	(f(s)-f(t))(g(s)-g(t))\geq 0
	\]
	for $\mu\times\mu$-a.e. $(s,t)\in T\times T$,
	then $f=g$ a.e. on $T$.
\end{lemma}

\begin{proof}
	For any $\lambda>0$, let
	\[
	A_\lambda=\{t\in T:f(t)>\lambda\},
	\quad
	B_\lambda=\{t\in T:g(t)>\lambda\}.
	\]
	Since $f$ and $g$ are equimeasurable, we have
	\[
	\mu(A_\lambda)=\mu(B_\lambda)<\infty,
	\]
	which implies that
	\[
	\mu(A_\lambda\setminus B_\lambda)
	=\mu(B_\lambda\setminus A_\lambda).
	\]
	Suppose that
	\[
	\mu(A_\lambda\setminus B_\lambda)
	=\mu(B_\lambda\setminus A_\lambda)>0.
	\]
	For any $s\in A_\lambda\setminus B_\lambda$
	and $t\in B_\lambda\setminus A_\lambda$,
	we have
	\[
	f(s)>\lambda\geq f(t)
	\quad\text{and}\quad
	g(t)>\lambda\geq g(s).
	\]
	Consequently,
	\[
	(f(s)-f(t))(g(s)-g(t))<0, \;\;s\in A_{\lambda}\backslash B_{\lambda},\;\; t\in B_{\lambda}\backslash A_{\lambda}
	\]
	we obtain a contradiction.
	Hence
	\[
	\mu(A_\lambda\setminus B_\lambda)
	=\mu(B_\lambda\setminus A_\lambda)=0
	\]
	for every $\lambda>0$.
	Since
	\[
	\{t\in T:f(t)>g(t)\}
	=\bigcup_{q\in\mathbb Q_+}(A_q\setminus B_q)
	\]
	and
	\[
	\{t\in T:g(t)>f(t)\}
	=\bigcup_{q\in\mathbb Q_+}(B_q\setminus A_q),
	\]
	we have
	\[
	\mu\{t\in T:f(t)>g(t)\}
	=\mu\{t\in T:g(t)>f(t)\}=0.
	\]
	Therefore, $f=g$ a.e. on $T$.
\end{proof}

\begin{lemma}[\cite{Zucca2008}, Theorem 3.1]
	\label{lem:chebyshev}
	Let $(T,\Sigma,\mu)$ be a finite measure space
	with $0<\mu(T)<\infty$, and let
	$f,g,fg\in L^1(\mu)$.
	Suppose that $f$ and $g$ are correlated, i.e.,
	\[
	(f(s)-f(t))(g(s)-g(t))\geq 0
	\]
	for $\mu\times\mu$-a.e. $(s,t)\in T\times T$.
	Then
	\[
	\mu(T)\int_T f(t)g(t)\,d\mu(t)
	\geq
	\int_T f(t)\,d\mu(t)
	\int_T g(t)\,d\mu(t).
	\]
	Moreover, equality holds if and only if
	at least one of $f$ and $g$ is constant
	a.e. on $T$.
\end{lemma}

\section{Main Results}\label{MainResult}

\subsection{
	Norm expression of $\|\cdot\|_{\mathcal{M}_{\varphi, \omega}}$
	}
	\label{Normexpression}

	For arbitrary $f\in\mathcal{M}_{\varphi,\omega}$, define
	\begin{align*}
		k_{\mathcal{M}}^{*}(f)
		&=\inf\left\{k>0:
		\int_{0}^{\infty}
		\psi\left(p\left(
		\frac{kf^{*}(t)}{\omega^{f^{*}}(t)}
		\right)\right)
		\omega^{f^{*}}(t)\,dt\geq1\right\},\\
		k_{\mathcal{M}}^{**}(f)
		&=\sup\left\{k>0:
		\int_{0}^{\infty}
		\psi\left(p\left(
		\frac{kf^{*}(t)}{\omega^{f^{*}}(t)}
		\right)\right)
		\omega^{f^{*}}(t)\,dt\leq1\right\}.
	\end{align*}
	Let
	\[
	K_{\mathcal{M}}(f)
	=[k_{\mathcal{M}}^{*}(f),k_{\mathcal{M}}^{**}(f)].
	\]

\begin{lemma}\label{lem:inverse_level_representation}\cite{2019abstractlorentz}
Let $\varphi$ be an Orlicz function and $f\in L_{0}$ such that $P_{\varphi, \omega}(f)<\infty$.
Then the inverse function $\omega^{f^{*}}$ satisfies $\omega^{f^{*}}\prec \omega$ and
\begin{align*}
&P_{\varphi, \omega}(f)=\int_{R^{+}}\varphi(\frac{(f^{*})^{0}}{\omega})\omega(t)dt
=\int_{R^{+}}\varphi(\frac{f^{*}}{\omega^{f^{*}}})\omega^{f^{*}}(t)dt,\\
&\rho_{\psi, \omega}\left(p\left(\frac{(f^{*})^{0}}{\omega}\right)\right)
=\int_{R^{+}}\psi\left(p\left(\frac{f^{*}}{\omega^{f^{*}}}\right)\right)
\omega^{f^{*}}(t)dt.
\end{align*}
\end{lemma}

Let us explore the expressions of Orlicz norm in $\mathcal{M}_{\varphi, \omega}^{o}$ generated by arbitrary Orlicz function.
\begin{theorem}\label{Norminkothedual}
Assume $\varphi$ is an Orlicz function and $\omega$ is a decreasing weight. Let $0\neq v\in\mathcal{M}_{\varphi,\omega}^{o}$.\\
(1) If $\varphi$ is an $N$-function, then $k_{\mathcal{M}}^{**}(v)<\infty$.\\
(2) If $\varphi$ satisfies $\lim_{t\rightarrow\infty}\frac{\varphi(t)}{t}=B<\infty$ and $\lim_{t\rightarrow\infty}(Bt-\varphi(t))=\infty$, then $k_{\mathcal{M}}^{**}(v)<\infty$.\\
(3) If $\varphi$ satisfies $\lim_{t\rightarrow\infty}\frac{\varphi(t)}{t}=B<\infty$ and $\lim_{t\rightarrow\infty}(Bt-\varphi(t))<\infty$, and $\psi(B)\int_0^{\mu(\operatorname{supp}v)}\omega(t)dt>1$,
then $k_{\mathcal{M}}^{**}(v)<\infty$.\\
(4) If $\varphi$ satisfies $\lim_{t\rightarrow\infty}\frac{\varphi(t)}{t}=B<\infty$ and $\lim_{t\rightarrow\infty}(Bt-\varphi(t))<\infty$, and
$\psi(B)\int_0^{\mu(\operatorname{supp}v)}\omega(t)dt\leq1$,
$\|v\|_{\mathcal{M}_{\varphi,\omega}}^{o}
=B\int_0^{\mu(\operatorname{supp}v)}v^*(t)dt
$.

In cases (1)--(3), $K_{\mathcal{M}}(v)\neq\emptyset$. Whenever $K_{\mathcal{M}}(v)\neq\emptyset$, we have
\[
\|v\|_{\mathcal{M}_{\varphi,\omega}}^{o}
=\frac{1}{k}(1+P_{\varphi,\omega}(kv)),
\quad k\in K_{\mathcal{M}}(v).
\]
\end{theorem}
\begin{proof}
(1) The proof is given in \cite[Theorem 2.11]{Wang2024}.\\
(2) The condition $\lim_{t\rightarrow\infty}(Bt-\varphi(t))=\infty$ is equivalent to $\psi(B)=\infty$. Choose $t_v\in(0,\mu(\operatorname{supp}v))$ such that $(v^*)^0(t_v)>0$. Since
$
\lim_{u\rightarrow\infty}\psi(p(u))=\infty
$,
there exists $u_v>0$ such that
$
\psi(p(u_v))\int_0^{t_v}\omega(t)dt>1
$.
Define
$
k_v=\frac{u_v\omega(t_v)}{(v^*)^0(t_v)}
$.
Since $(v^*)^0/\omega$ is non-increasing, we have
\begin{align*}
\int_{R^+}\psi\left(p\left(
\frac{k_v(v^*)^0(t)}{\omega(t)}
\right)\right)\omega(t)dt\geq\int_0^{t_v}\psi(p(u_v))\omega(t)dt>1.
\end{align*}
Thus $k_{\mathcal{M}}^*\leq k_{\mathcal{M}}^{**}\leq k_v<\infty$.\\
(3) Choose $0<a<\mu(\operatorname{supp}v)$ such that
$
\psi(B)\int_0^a\omega(t)dt>1
$
and $(v^*)^0(a)>0$. Since $\lim_{u\rightarrow\infty}p(u)=B$, there exists $u_v>0$ such that
$\psi(p(u_v))\int_0^a\omega(t)dt>1$.
Define
$
k_v'=\frac{u_v\omega(a)}{(v^*)^0(a)}
$.
Since $(v^*)^0/\omega$ is non-increasing, we have
\begin{align*}
\int_{R^+}\psi\left(p\left(
\frac{k_v'(v^*)^0(t)}{\omega(t)}
\right)\right)\omega(t)dt\geq\int_0^a\psi(p(u_v))\omega(t)dt>1.
\end{align*}
Thus $k_{\mathcal{M}}^*\leq k_{\mathcal{M}}^{**}\leq k_v'<\infty$.\\
(4) Note that $\psi(B)<\infty$ and $\psi(u)=\infty$ for any $u>B$. Hence, for any $x\in\Lambda_{\psi,\omega}$ satisfying $\rho_{\psi,\omega}(x)\leq1$, we have $|x(t)|\leq B$ a.e. on $R^+$ and
\[
\int_{R^+}x(t)v(t)dt
\leq\int_0^\infty x^*(t)v^*(t)dt
\leq B\int_0^\infty v^*(t)dt.
\]
For
$
x_0(t)=B\operatorname{sgn}(v(t))
\chi_{\operatorname{supp}v}(t),
$
we have
$
x_0^*=B\chi_{(0,\mu(\operatorname{supp}v))}
$
and
$
\rho_{\psi,\omega}(x_0)
=\int_0^{\mu(\operatorname{supp}v)}
\psi(B)\omega(t)dt\leq1.
$
Moreover,
$
\int_{R^+}x_0(t)v(t)dt
=B\int_0^{\mu(\operatorname{supp}v)}v^*(t)dt.
$
Thus, by K\"{o}the duality,
\[
\|v\|_{\mathcal{M}_{\varphi,\omega}}^{o}
=B\int_0^{\mu(\operatorname{supp}v)}v^*(t)dt.
\]
\end{proof}

\subsection{Supporting functionals in arbitrary Orlicz-Lorentz spaces}\label{Supportingfunctional}
\subsubsection{Supporting functionals of $x\in B(\Lambda_{\varphi, \omega}
)$}

\begin{theorem}\label{normattainluxemburg}For arbitrary Orlicz function $\varphi$ and decreasing weight $\omega$, $f\in \Lambda_{\varphi, \omega}^{*}$. Then
$f=L_{v}+s\:(0\neq v\in \mathcal{M}_{\psi, \omega}^{o}, s\in F, K_{\mathcal{M}}(v)\neq \emptyset)$ is norm attainable at $x\in S(\Lambda_{\varphi, \omega})$ if and only if\\
(1)$\int_{R^{+}}x(t)v(t)dt=\int_{R^{+}}x^{*}(t)v^{*}(t)dt$ \\
(2)$\rho_{\varphi, \omega}(x)=1$.\\
(3)$s(x)=\|s\|$.\\
(4)$\int_{0}^{\infty}kv^{*}(t)x^{*}(t)dt=\rho_{\varphi, \omega}(x)+P_{\psi,\omega}(kv)$, $k\in K_{\mathcal{M}}(v)$.
\end{theorem}
\begin{proof}
\textsl{Necessity.}
Assume that $f(x)=\|f\|^{o}$ and let
$k\in K_{\mathcal{M}}(v)$.
By the Hardy--Littlewood inequality
(Lemma~\ref{lem:hardy_littlewood}),
Young's inequality, the representation of
$P_{\psi,\omega}$ (Lemma~\ref{lem:inverse_level_representation}),
the dual norm decomposition
(Lemma~\ref{lem:dual_norm_decomposition}),
and Theorem~\ref{Norminkothedual}, we have
\begin{align*}
\|f\|^{o}
&=f(x)=\int_{R^{+}}x(t)v(t)\,dt+s(x)\\
&\leq\int_{R^{+}}x^{*}(t)v^{*}(t)\,dt+s(x)\\
&=\frac{1}{k}\int_{R^{+}}
 x^{*}(t)\frac{kv^{*}(t)}{\omega^{v^{*}}(t)}
 \omega^{v^{*}}(t)\,dt+s(x)\\
&\leq\frac{1}{k}\left(
 \int_{R^{+}}\varphi(x^{*}(t))\omega^{v^{*}}(t)\,dt
 +\int_{R^{+}}\psi\left(
 \frac{kv^{*}(t)}{\omega^{v^{*}}(t)}\right)
 \omega^{v^{*}}(t)\,dt\right)+s(x)\\
&\leq\frac{1}{k}\left(
 \rho_{\varphi,\omega}(x)+P_{\psi,\omega}(kv)\right)
 +\|s\|^{o}\\
&\leq\frac{1}{k}\left(1+P_{\psi,\omega}(kv)\right)
 +\|s\|^{o}\\
&=\|v\|_{\mathcal{M}_{\psi,\omega}}^{o}+\|s\|^{o}
 =\|f\|^{o}.
\end{align*}
Here we used $\omega^{v^{*}}\prec\omega$ and
$\rho_{\varphi,\omega}(x)\leq 1$;
Since equality holds throughout, we obtain
\begin{align*}
&\rho_{\varphi,\omega}(x)=1,\qquad
s(x)=\|s\|^{o}=\|s\|,\\
&\int_{R^{+}}kv^{*}(t)x^{*}(t)\,dt
=\rho_{\varphi,\omega}(x)+P_{\psi,\omega}(kv),\\
&\int_{R^{+}}x^{*}(t)v^{*}(t)\,dt
=\int_{R^{+}}x(t)v(t)\,dt.
\end{align*}

\textsl{Sufficiency.}
By conditions (1)--(4), Theorem~\ref{Norminkothedual},
and Lemma~\ref{lem:dual_norm_decomposition}, we have
\begin{align*}
f(x)
&=\int_{R^{+}}x(t)v(t)\,dt+s(x)\\
&=\frac{1}{k}\left(
\rho_{\varphi,\omega}(x)+P_{\psi,\omega}(kv)\right)
+\|s\|^{o}\\
&=\|v\|_{\mathcal{M}_{\psi,\omega}}^{o}+\|s\|^{o}
=\|f\|^{o}.
\end{align*}
Thus $f$ attains its norm at $x$.
\end{proof}

\begin{theorem}\label{inverse_weight_nonconstant}
Let $v$ satisfy conditions (1)--(4) of Theorem
\ref{normattainluxemburg}. If $I\subset R^{+}$ is an interval
such that $x^{*}$ is not constant on any nonempty subinterval
of $I$, then
\begin{equation*}
\omega^{v^{*}}(t)=\omega(t),\quad\text{a.e. on }I.
\end{equation*}
\end{theorem}
\begin{proof}
By conditions (1) and (4), Young's inequality, the representation
of $P_{\psi,\omega}$ and the fact that $\omega^{v^{*}}\prec\omega$,
\begin{align*}
&\rho_{\varphi,\omega}(x)+P_{\psi,\omega}(kv)\\
&=\int_{R^{+}}kx^{*}(t)v^{*}(t)\,dt\\
&=\int_{R^{+}}x^{*}(t)
\frac{kv^{*}(t)}{\omega^{v^{*}}(t)}
\omega^{v^{*}}(t)\,dt\\
&\leq\int_{R^{+}}\varphi(x^{*}(t))
\omega^{v^{*}}(t)\,dt
+P_{\psi,\omega}(kv)\\
&\leq\rho_{\varphi,\omega}(x)
+P_{\psi,\omega}(kv).
\end{align*}
Since equality holds throughout, we obtain
\begin{equation}\label{eq:inverse_weight_integral}
\int_{R^{+}}\varphi(x^{*}(t))\omega^{v^{*}}(t)\,dt
=\int_{R^{+}}\varphi(x^{*}(t))\omega(t)\,dt.
\end{equation}
Since $\omega^{v^{*}}\prec\omega$, we have
\begin{equation}\label{eq:inverse_weight_majorization}
\int_0^t\omega^{v^{*}}(s)\,ds
\leq\int_0^t\omega(s)\,ds,\qquad t>0.
\end{equation}
For arbitrary $\lambda>0$, let
\begin{equation*}
t_{\lambda}
=\mu\{t>0:\varphi(x^{*}(t))>\lambda\}.
\end{equation*}
we obtain
\begin{align*}
0
&=\int_{R^{+}}\varphi(x^{*}(t))
\big(\omega(t)-\omega^{v^{*}}(t)\big)\,dt\\
&=\int_0^{\infty}\left(
\int_0^{t_{\lambda}}\omega(t)\,dt
-\int_0^{t_{\lambda}}\omega^{v^{*}}(t)\,dt
\right)d\lambda.
\end{align*}
By \eqref{eq:inverse_weight_majorization}, the integrand
is non-negative. Hence
\begin{equation}\label{eq:inverse_weight_superlevels}
\int_0^{t_{\lambda}}\omega(t)\,dt
=\int_0^{t_{\lambda}}\omega^{v^{*}}(t)\,dt
\end{equation}
for almost every $\lambda>0$.

Now let $a<b$ with $(a,b)\subset I$ and choose
$a<t_1<t_2<b$. Since $x^{*}$ is non-increasing and is not
constant on any nonempty subinterval of $I$, we have
\begin{equation*}
\varphi(x^{*}(t_1))>\varphi(x^{*}(t_2)).
\end{equation*}
For almost every
$\lambda\in(\varphi(x^{*}(t_2)),\varphi(x^{*}(t_1)))$,
there exists $t_{\lambda}\in(a,b)$ satisfying
\eqref{eq:inverse_weight_superlevels}.
Consequently, the set of points $t\in I$ such that
\begin{equation*}
\int_0^t\omega(s)\,ds
=\int_0^t\omega^{v^{*}}(s)\,ds
\end{equation*}
is dense in $I$. Since both integrals are continuous
functions of $t$, the equality holds for every $t\in I$.
Therefore, for arbitrary $a<b$ in $I$,
\begin{equation*}
\int_a^b\omega(t)\,dt
=\int_a^b\omega^{v^{*}}(t)\,dt.
\end{equation*}
It follows that
\begin{equation*}
\omega^{v^{*}}(t)=\omega(t),\quad\text{a.e. on }I.
\end{equation*}
\end{proof}
Since condition (4) gives
\begin{equation*}
p_{-}(x^{*}(t))\omega^{v^{*}}(t)\leq  kv^{*}(t)\leq  p(x^{*}(t))\omega^{v^{*}}(t)
\end{equation*}
Therefore we have the following theorem:

\begin{theorem}\label{1110}
Assume $x\in \Lambda_{\varphi,\omega}$. If $x^*$ has no maximal constant interval in $(0,\mu(\operatorname{supp}x))$, then $f=L_v+s$, $\|f\|^{o}$ is a supporting functional of $x$ if and only if\\
(1) $\int_{R^+}x(t)v(t)dt=\int_{R^+}x^*(t)v^*(t)dt$.\\
(2) $s(x)=\|s\|$.\\
(3) $P_{\psi,\omega}(v)+\|s\|=1$.\\
(4) $p_-(x^*(t))\omega(t)\leq kv^*(t)\leq p(x^*(t))\omega(t)$, a.e. on $R^+$, where $k\in K_{\mathcal{M}}(v)$.\\
Moreover, if $x^*$ has maximal constant intervals, conditions (1)--(4) are sufficient for $f=L_v+s$ to be a supporting functional of $x$.
\end{theorem}

\begin{lemma}\label{lem:singular_functional_existence_recalled}\cite[Theorem 2.48]{Chen1996}
Let $x\in \Lambda_{\varphi, \omega}$, and $\theta(x)\neq 0$. Then there exist two singular functionals $s_{1}$ and $s_{2}$ such that $s_{1}\neq s_{2}$ and $s_{1}(x)=s_{2}(x)=\theta(x)$.
\end{lemma}

\begin{theorem}\label{thm:gradient_regular_functionals}\cite[Theorem 3.3]{Wang2024}
Let $x\in \Lambda_{\varphi, \omega}$, then $Grad(x) \subset\mathcal{M}_{\psi, \omega}^{o}$ if and only if $\theta(x)<1$.
\end{theorem}

\subsubsection{Supporting functionals of $x \in B(\Lambda_{\varphi, \omega}^{o})$}

\begin{theorem}\label{NormattainOrlicznorm}\cite[Theorem 3.1]{Wang2024}
Let $\varphi$ be an Orlicz function and $\omega$ be a decreasing weight.
$f=L_{v}+s(0\neq v\in \mathcal{M}_{\psi, \omega}, s\in F)$ is norm attainable at $x\in S(\Lambda_{\varphi, \omega}^{o})$ ($K(x)\neq \emptyset$) if and only if\\
(1)$\int_{R^{+}}x(t)v(t) dt=\int_{R^{+}}x^{*}(t)v^{*}(t) dt$ \\
(2)$s(kx)=\|s\|$.\\
(3)$P_{\varphi, \omega}(\frac{v}{\|f\|})+\frac{\|s\|}{\|f\|}=1$.\\
(4)$\int_{0}^{\infty}\frac{kv(t)x(t)}{\|f\|}dt=\rho_{\varphi, \omega}(kx)+P_{\psi,\omega}(\frac{v}{\|f\|})$ where
$k\in K(x)$.\\
\end{theorem}
\begin{proof}
\textsl{Necessity.}
Assume that $f(x)=\|f\|$ and let $k\in K(x)$.
By Lemma~\ref{lem:hardy_littlewood},
Young's inequality,
Lemmas~\ref{lem:inverse_level_representation}
and~\ref{lem:dual_norm_decomposition},
we have
\begin{align*}
1
&=\frac{f(x)}{\|f\|}
=\frac{1}{k}\left(
\int_{R^{+}}\frac{kx(t)v(t)}{\|f\|}\,dt
+\frac{s(kx)}{\|f\|}\right)\\
&\leq\frac{1}{k}\left(
\int_{R^{+}}\frac{kx^{*}(t)v^{*}(t)}{\|f\|}\,dt
+\frac{s(kx)}{\|f\|}\right)\\
&=\frac{1}{k}\left(
\int_{R^{+}}kx^{*}(t)
\frac{v^{*}(t)}{\|f\|\omega^{v^{*}}(t)}
\omega^{v^{*}}(t)\,dt
+\frac{s(kx)}{\|f\|}\right)\\
&\leq\frac{1}{k}\left(
\int_{R^{+}}\varphi(kx^{*}(t))\omega^{v^{*}}(t)\,dt
+\int_{R^{+}}\psi\left(
\frac{v^{*}(t)}{\|f\|\omega^{v^{*}}(t)}\right)
\omega^{v^{*}}(t)\,dt
+\frac{s(kx)}{\|f\|}\right)\\
&\leq\frac{1}{k}\left(
\rho_{\varphi,\omega}(kx)
+P_{\psi,\omega}\left(\frac{v}{\|f\|}\right)
+\frac{\|s\|}{\|f\|}\right)\\
&\leq\frac{1}{k}\left(1+\rho_{\varphi,\omega}(kx)\right)\\
&=\|x\|_{\varphi,\omega}^{o}\\
&=1.
\end{align*}
Moreover, by the definition of
$\|v\|_{\mathcal{M}_{\psi,\omega}}$,
the convexity of $P_{\psi,\omega}$,
and Lemma~\ref{lem:dual_norm_decomposition}, we obtain
\begin{equation*}
P_{\psi,\omega}\left(\frac{v}{\|f\|}\right)
+\frac{\|s\|}{\|f\|}\leq \frac{\|v\|_{\mathcal{M}_{\psi, \omega}}}{\|f\|}+\frac{\|s\|}{\|f\|}=1.
\end{equation*}
Since equality holds throughout, we obtain
\begin{align*}
&s(kx)=\|s\|,\\
&P_{\psi,\omega}\left(\frac{v}{\|f\|}\right)
+\frac{\|s\|}{\|f\|}=1,\\
&\int_{R^{+}}\frac{kx(t)v(t)}{\|f\|}\,dt
=\rho_{\varphi,\omega}(kx)
+P_{\psi,\omega}\left(\frac{v}{\|f\|}\right)
\end{align*}
and
\begin{equation*}
\int_{R^{+}}x^{*}(t)v^{*}(t)\,dt
=\int_{R^{+}}x(t)v(t)\,dt.
\end{equation*}

\textsl{Sufficiency.}
Conversely, by conditions (2)--(4), 
and $k\in K(x)$, we have
\begin{align*}
\frac{f(x)}{\|f\|}
&=\frac{1}{k}\left(
\int_{R^{+}}\frac{kx(t)v(t)}{\|f\|}\,dt
+\frac{s(kx)}{\|f\|}\right)\\
&=\frac{1}{k}\left(
\rho_{\varphi,\omega}(kx)
+P_{\psi,\omega}\left(\frac{v}{\|f\|}\right)
+\frac{\|s\|}{\|f\|}\right)\\
&=\frac{1}{k}\left(1+\rho_{\varphi,\omega}(kx)\right)
=\|x\|_{\varphi,\omega}^{o}=1.
\end{align*}
Thus $f$ attains its norm at $x$.
\end{proof}

\begin{theorem}\label{th14}\cite[Theorem 3.7]{Wang2024}
For arbitrary Orlicz function $\varphi$ and decreasing weight $\omega$. Let $x\in S(\Lambda_{\varphi, \omega}^{o})$ and $K(x)\neq \emptyset$. Then $Grad(x)\subset \mathcal{M}_{\psi, \omega}$
if and only if one of the following conditions is satisfied.\\
	(1) $\theta(kx)<1$, $k\in K(x)$.\\
	(2) $P_{\psi,\omega}(p_{-}(kx^{*})\omega)=\rho_{\psi, \omega}(p_{-}(kx))=1$.
\end{theorem}

\begin{theorem}\cite[Theorem 3.8]{Wang2024}\label{Th15}
Assume $\varphi$ is an Orlicz function and $\omega$ is a decreasing weight, $v\in \mathcal{M}_{\psi, \omega}$ satisfies the following:\\
	(1) $P_{\psi, \omega}(v)=1$, $\int_{R^{+}} x(t)v(t)dt=\int_{R^{+}}x^{*}(t)v^{*}(t)dt$. \\
	(2) $p_{-}(kx^{*}(t))\omega(t)\leq v^{*}(t)\leq p(kx^{*}(t))\omega(t)$ a.e in $R^{+}$ where $k\in K(x)$ and $\sigma$ is a measure preserving transformation such that $|x|=x^{*}\circ \sigma$, i.e.,
\begin{equation*}
p_{-}(kx^{*}(t))\omega(t)\leq v^{*}(t) \leq p(kx^{*}(t))\omega(t), a.e.\:on\:R^{+}.
\end{equation*}
then $v$ is a supporting functional of $x$.
\end{theorem}

\subsection{Exposed point in Orlicz-Lorentz space}\label{Exposed}
\begin{theorem}\label{thm:exposed_luxemburg}
Let $\varphi$ be an N-function and $\omega$ be a non-increasing weight.
Assume that $x\in S(\Lambda_{\varphi,\omega})$
and $K(x)\neq\emptyset$.
Then $x$ is an exposed point of $B(\Lambda_{\varphi,\omega})$
if and only if the following conditions hold:

(1) $\mu\{t\in R^+:|x(t)|\in S'\}=0$; or there
exists $c\in S'$ such that
\[
\mu\{t\in R^+:|x(t)|\in
(S'\setminus\{c\})\cup A'\cup B'\}=0,
\]
and $\omega$ is not constant a.e. on
$\{t\in R^+:x^*(t)=c\}$.

(2) $\rho_{\varphi,\omega}(x)=1$.

(3) $p_-(x^*)\omega\in\mathcal M_{\psi,\omega}$.

(4) Let
$E_1=\{t\in R^+:|x(t)|\in A'\}$ and
$E_2=\{t\in R^+:|x(t)|\in B'\}$.
Then $\mu E_1\cdot\mu E_2=0$.
\end{theorem}

\begin{proof}
\textit{Necessity of (1).}
Suppose that $x$ is an exposed point of $B(\Lambda_{\varphi,\omega})$, then $x$ is an extreme point. Without loss of generality, assume $x(t)\geq 0$. Suppose that condition (1) does not hold. Then
\[
\mu\{t\in R^+:|x(t)|\in S'\}>0,
\]
and for every $c\in S'$, either
\[
\mu\{t\in R^+:|x(t)|\in
(S'\setminus\{c\})\cup A'\cup B'\}>0,
\]
or 
\[
\mu\{t\in R^+:|x(t)|\in
(S'\setminus\{c\})\cup A'\cup B'\}=0,
\]
and $\omega$ is constant a.e. on
$\{t\in R^+:x^*(t)=c\}$.
We consider the following three cases.

\textit{Case 1.}
For every $c\in S'$,
\[
\mu\{t\in R^+:|x(t)|\in S'\setminus\{c\}\}>0.
\]

\textit{Case 2.}
There exists $c\in S'$ such that
\[
\mu\{t\in R^+:|x(t)|\in S'\setminus\{c\}\}=0,
\]
and $\omega$ is constant a.e. on
$\{t\in R^+:x^*(t)=c\}$.

\textit{Case 3.}
There exists $c\in S'$ such that
\[
\mu\{t\in R^+:|x(t)|\in S'\setminus\{c\}\}=0,
\]
and $\omega$ is not constant a.e. on
$\{t\in R^+:x^*(t)=c\}$.
Since condition (1) does not hold, we have
\[
\mu\{t\in R^+:|x(t)|\in A'\cup B'\}>0.
\]
Then we start to prove the necessity of (1)

\textit{Case 1.}
Assume that for every $c\in S'$, $\mu\{t\in R^+:x(t)\in S'\setminus\{c\}\}>0$. 
Then there exist two disjoint intervals $(a_i,b_i)$, $i=1,2$, contained in the interiors of affine intervals of $\varphi$, such that
\[
\mu\{t\in R^+:a_i<x(t)<b_i\}>0,\quad i=1,2.
\]
Choose $\varepsilon_1,\varepsilon_2>0$ such that $\varepsilon_i(b_i-a_i)<1$ and
\begin{align*}
\varepsilon_1\int_{\{a_1<x^*<b_1\}}p(x^*)(x^*-a_1)(b_1-x^*)\omega(t)\,dt=\varepsilon_2\int_{\{a_2<x^*<b_2\}}p(x^*)(x^*-a_2)(b_2-x^*)\omega(t)\,dt.
\end{align*}
Define
\begin{align*}
x'&=x+\varepsilon_1(x-a_1)(b_1-x)\chi_{\{a_1<x<b_1\}}-\varepsilon_2(x-a_2)(b_2-x)\chi_{\{a_2<x<b_2\}},\\
x''&=x-\varepsilon_1(x-a_1)(b_1-x)\chi_{\{a_1<x<b_1\}}+\varepsilon_2(x-a_2)(b_2-x)\chi_{\{a_2<x<b_2\}}.
\end{align*}
Define
\[
g_1(t)=
\begin{cases}
t+\varepsilon_1(t-a_1)(b_1-t),&a_1<t<b_1,\\
t-\varepsilon_2(t-a_2)(b_2-t),&a_2<t<b_2,\\
t,&\text{otherwise},
\end{cases}
\]
and
\[
g_2(t)=
\begin{cases}
t-\varepsilon_1(t-a_1)(b_1-t),&a_1<t<b_1,\\
t+\varepsilon_2(t-a_2)(b_2-t),&a_2<t<b_2,\\
t,&\text{otherwise}.
\end{cases}
\]
Since
\[
1\pm\varepsilon_i(a_i+b_i-2t)>0,\quad a_i<t<b_i,
\]
and $g_1(a_i)=g_2(a_i)=a_i$, $g_1(b_i)=g_2(b_i)=b_i$, both $g_1$ and $g_2$ are strictly increasing on $R^+$. Thus $x'=g_1(x)$ and $x''=g_2(x)$. Therefore
\begin{align*}
(x')^*=(g_{1}(x))^{*}=g_1(x^*)&=x^*+\varepsilon_1(x^*-a_1)(b_1-x^*)\chi_{t:\{a_1<x^*(t)<b_1\}}\\
&\quad-\varepsilon_2(x^*-a_2)(b_2-x^*)\chi_{\{t:a_2<x^*(t)<b_2\}},\\
(x'')^*=g_2(x)^{*}=g_2(x^*)&=2x^*-(x')^*.
\end{align*}
Since $\varphi$ is affine on both intervals,
\[
\rho_{\varphi,\omega}(x')=\rho_{\varphi,\omega}(x'')=\rho_{\varphi,\omega}(x)\leq1.
\]
But
\[
x=\frac{x'+x''}{2},\quad x'\ne x'',
\]
a contradiction. $x$ is not an extreme point, thus $x$ is not an exposed point.

\textit{Case 2.}
Assume that there exists $c\in S'$ such that
\[
\mu\{t:x(t)\in S'\setminus\{c\}\}=0,
\]
and $\omega$ is constant a.e. on $G(c)=\{t:x^*(t)=c\}=(a,b)$.
Since $S'$ is open and $c\in S'$, there exists
$\varepsilon_0>0$ such that
$[c-\varepsilon_0,c+\varepsilon_0]\subset S'$.
By the assumption
\[
\mu\{t:x(t)\in S'\setminus\{c\}\}=0,
\]
we have, for any $0<\varepsilon\leq\varepsilon_0$,
\[
\mu\{t:c-\varepsilon\leq x^*(t)\leq c+\varepsilon,
\ x^*(t)\neq c\}=0.
\]
Hence, up to a set of measure zero,
\[
\{t: x^*(t)=c \}=\{t:c-\varepsilon\leq x^*(t)
\leq c+\varepsilon\}.
\]
Choose two disjoint measurable sets $G_1,G_2\subset\{t\in R^+:x(t)=c\}$ such that
\[
\mu G_1=\mu G_2=\frac{b-a}{2}.
\]
For sufficiently small $\varepsilon>0$, define
\begin{equation*}
x'=x+\varepsilon\chi_{G_1}-\varepsilon\chi_{G_2},\\
x''=x-\varepsilon\chi_{G_1}+\varepsilon\chi_{G_2}.
\end{equation*}
Then
\[
(x')^*(t)=(x'')^*(t)=
\begin{cases}
c+\varepsilon,&a<t<\dfrac{a+b}{2},\\
c-\varepsilon,&\dfrac{a+b}{2}<t<b,\\
x^*(t),&\text{otherwise}.
\end{cases}
\]
Since $\varphi$ is affine on $[c-\varepsilon,c+\varepsilon]$ and $\omega$ is constant a.e. on $(a,b)$,
\[
\rho_{\varphi,\omega}(x')=\rho_{\varphi,\omega}(x'')=\rho_{\varphi,\omega}(x)\leq1.
\]
But
\[
x=\frac{x'+x''}{2},\quad x'\ne x'',
\]
a contradiction.

\textit{Case 3.}
Assume that there exists $c\in S'$ such that
\[
\mu\{t:x(t)\in S'\setminus\{c\}\}=0,\quad
\mu\{t:x(t)\in A'\cup B'\}>0.
\]
Suppose that $\mu\{t:x(t)\in A'\}>0$. Choose $a_i\in A'$ such that
$\mu\{t:x(t)=a_i\}>0$.
Let $f=L_v+s\in\operatorname{Grad}(x)$ expose $x$. 
If $v=0$, choose $\mu G<\infty$,  $0\ne x\chi_G\in E_{\varphi,\omega}$. Then
\[
f(x-x\chi_G)=s(x)=1,\quad
\|x-x\chi_G\|_{\varphi,\omega}\leq1,
\]
a contradiction. Thus $v\ne0$. Let $k\in K_{\mathcal{M}}(v)$.
By Young's equality and the one-sided limits in \eqref{eq:inverse_weight_superlevels},
\[
\int_{G(d)}\omega^{v^*}(t)\,dt
=\int_{G(d)}\omega(t)\,dt,\quad
kv^*(t)=p(d)\omega^{v^*}(t)
\quad\text{a.e. on }G(d),\quad d=c,a_i.
\]
where $G(d)=\{t: x^{*}(t)=d\}$. Since $\mu\{t: x(t)\in S^{\prime}\backslash \{c\}\}=0$. 
According to the method in Case 2, there exists $\varepsilon_{0}>0$ such that
\begin{equation*}
	\mu\{t: x^{*}(t)=c\}=\mu\{t: c-\varepsilon_{0}<x_{0}<c+\varepsilon_{0}\}
\end{equation*}
Choose $0<\varepsilon,\delta<\varepsilon_{0}$ such that
\begin{equation*}\label{120601}
\varepsilon p(a_i)\int_{G(a_i)}\omega(t)\,dt
=\delta p(c)\int_{G(c)}\omega(t)\,dt.
\end{equation*}
Define
\[
x'=x+\varepsilon\chi_{\{t:x(t)=a_i\}}-\delta\chi_{\{t:x(t)=c\}}.
\]

By the measure-preserving property of $\sigma$,
for every $\lambda\geq0$, we have
\begin{align*}
	\mu\{t\in R^+:x'(t)>\lambda\}
	={}&\mu\{t\in R^+:
	x^*(\sigma(t))
	+\varepsilon\chi_{G(a_i)}(\sigma(t))
	-\delta\chi_{G(c)}(\sigma(t))>\lambda\}\\
	={}&\mu\{t\in R^+:
	x^*(t)+\varepsilon\chi_{G(a_i)}(t)
	-\delta\chi_{G(c)}(t)>\lambda\}.
\end{align*}
Thus $x'$ and
$x^*+\varepsilon\chi_{G(a_i)}-\delta\chi_{G(c)}$
have the same distribution function.
by the definition of the decreasing rearrangement,
\[
(x')^*(t)=x^*(t)+\varepsilon\chi_{G(a_i)}(t)
-\delta\chi_{G(c)}(t)
\quad\text{a.e. on }R^+.
\]
Consequently,
\[
x'(t)=(x')^*(\sigma(t))
\quad\text{a.e. on }R^+.
\]
Then from (\ref{120601}) we have
\[
\rho_{\varphi,\omega}(x')=\rho_{\varphi,\omega}(x)=1,\quad x'\ne x.
\]
Moreover, $s(x'-x)=0$, and
\begin{align*}
f(x')-f(x)
&=\varepsilon\int_{G(a_i)}v^*(t)\,dt
-\delta\int_{G(c)}v^*(t)\,dt\\
&=\frac{\varepsilon p(a_i)}{k}\int_{G(a_i)}\omega(t)\,dt
-\frac{\delta p(c)}{k}\int_{G(c)}\omega(t)\,dt=0.
\end{align*}
Thus $f(x')=f(x)=1$, a contradiction.
The case $\mu\{t:x(t)\in B'\}>0$ follows similarly by choosing $b_j\in B'$ and
\[
x'=x+\varepsilon\chi_{\{t:x(t)=c\}}-\delta\chi_{\{t:x(t)=b_j\}},
\]
where
\[
\varepsilon p(c)\int_{G(c)}\omega(t)\,dt
=\delta p(b_j)\int_{G(b_j)}\omega(t)\,dt.
\]
Therefore condition (1) is necessary.\\
\textit{Necessity of (2).}
Let $f=L_v+s$ expose $x$. As above, $v\ne0$. Since $\varphi$ is an $N$-function, $K_{\mathcal{M}}(v)\ne\varnothing$. By Theorem \ref{normattainluxemburg},
\[
f(x)=\|f\|^o,\quad x\in S(\Lambda_{\varphi,\omega})
\]
We have
\[
\rho_{\varphi,\omega}(x)=1.
\]
\textsl{
Necessity of (3)}.
We now prove the necessity of condition (3).
Let $f=L_v+s\in\operatorname{Grad}(x)$
be an exposing functional of $x$.
We first show that $v\neq0$.
Suppose that $v=0$. Choose a measurable set
$G$ of finite positive measure such that
$x\chi_G\neq0$ and $x\chi_G$ is bounded.
Then $x\chi_G\in E_{\varphi,\omega}$, and hence
\[
s(x\chi_G)=0.
\]
Since
\[
\|x-x\chi_G\|_{\varphi,\omega}\leq1,
\]
we obtain
\[
f(x-x\chi_G)=s(x)=1.
\]
But $x-x\chi_G\neq x$, which contradicts
the assumption that $f$ exposes $x$.
Therefore $v\neq0$.
Since the complementary function $\psi$
has superlinear growth at infinity,
Theorem \ref{Norminkothedual} gives
\[
K_{\mathcal M}(v)\neq\emptyset.
\]
Let $k\in K_{\mathcal M}(v)$.
By Theorem \ref{normattainluxemburg}, Young's inequality, the
representation of $P_{\psi,\omega}$,
and the inverse level function, we have
\begin{align*}
1+P_{\psi,\omega}(kv)
&=k\int_{R^+}x^*(t)v^*(t)\,dt\\
&\leq
\int_{R^+}
\varphi(x^*(t))\omega^{v^*}(t)\,dt
+P_{\psi,\omega}(kv)\\
&\leq
\rho_{\varphi,\omega}(x)
+P_{\psi,\omega}(kv)\\
&=1+P_{\psi,\omega}(kv).
\end{align*}

Since equality holds throughout, we obtain
\begin{align}
\int_{R^+}
\varphi(x^*(t))\omega^{v^*}(t)\,dt
=
\int_{R^+}
\varphi(x^*(t))\omega(t)\,dt.
\label{eq:exposed_luxemburg_weight_identity}
\end{align}
By Young's equality,
\begin{align}
p_-(x^*(t))
\leq
\frac{kv^*(t)}{\omega^{v^*}(t)}
\leq p(x^*(t))
\label{eq:exposed_luxemburg_young_bounds}
\end{align}
almost everywhere where the quotient is defined.
Since $\omega^{v^*}\prec\omega$, we have
\[
\int_0^t\omega^{v^*}(s)\,ds
\leq W(t),\qquad t>0.
\]
By \eqref{eq:exposed_luxemburg_weight_identity},
\begin{align*}
0
&=\int_{R^+}
\varphi(x^*(t))
\left(\omega(t)-\omega^{v^*}(t)\right)dt\\
&=\int_0^\infty
\left[
W\left(\mu\{\varphi(x^*)>\lambda\}\right)
-
\int_0^{\mu\{\varphi(x^*)>\lambda\}}
\omega^{v^*}(t)\,dt
\right]d\lambda.
\end{align*}
The integrand is non-negative.
Therefore it vanishes for almost every
$\lambda>0$.
taking one-sided limits gives
\[
\int_0^{\mu\{t:x^*(t)>u\}}
\omega^{v^*}(t)\,dt
=
\int_0^{\mu\{t:x^*(t)>u\}}
\omega(t)\,dt,
\qquad u>0,
\]
and
\[
\int_0^{\mu\{t:x^*(t)\geq u\}}
\omega^{v^*}(t)\,dt
=
\int_0^{\mu\{t:x^*(t)\geq u\}}
\omega(t)\,dt,
\qquad u>0.
\]
Since $\psi(p_-(x^*))$ is a non-negative
non-increasing function, $p_{-}(x^{*}(t))$ and $p(x^{*}(t))$ have the same level interval.

Since $\psi$ and $p_-$ are non-decreasing, by the
above equalities, for every $\lambda>0$, we have
\[
\int_{\{t:\psi(p_-(x^*(t)))>\lambda\}}\omega(t)\,dt
=
\int_{\{t:\psi(p_-(x^*(t)))>\lambda\}}
\omega^{v^*}(t)\,dt.
\]
Thus, by Tonelli's theorem, \eqref{eq:exposed_luxemburg_young_bounds}, and the monotonicity of $\psi$,
\begin{align}
\int_{R^+}
	\psi(p_-(x^*(t)))\omega(t)\,dt\notag
	&=	\int_0^\infty
	\int_{\{t:\psi(p_-(x^*(t)))>\lambda\}}
	\omega(t)\,dt\,d\lambda\notag\\
	&=
	\int_0^\infty
	\int_{\{t:\psi(p_-(x^*(t)))>\lambda\}}
	\omega^{v^*}(t)\,dt\,d\lambda\notag\\
	&=
	\int_{R^+}
	\psi(p_-(x^*(t)))\omega^{v^*}(t)\,dt	\label{eq:exposed_luxemburg_layercake_identity}\\
	&\leq
	\int_{R^+}
	\psi\left(
	\frac{kv^*(t)}{\omega^{v^*}(t)}
	\right)\omega^{v^*}(t)\,dt\\
	&=P_{\psi,\omega}(kv)<\infty
\end{align}
Thus
\[
p_-(x^*)\omega\in\mathcal M_{\psi,\omega}.
\]
\textsl{Necessity of
condition (4).}  
Suppose that
\[
\mu E_1\cdot\mu E_2>0.
\]
Since condition (1) is already proved,
we must have
\[
\mu\{t:x(t)\in S'\}=0.
\]
Choose $a_i\in A'$ and $b_j\in B'$
such that
\[
\mu\{t:x(t)=a_i\}>0,\qquad
\mu\{t:x(t)=b_j\}>0.
\]
Choose $\varepsilon,\delta>0$ sufficiently
small such that
\[
\varepsilon p(a_i)
\int_{\{t:x^*(t)=a_i\}}\omega(t)\,dt
=
\delta p(b_j)
\int_{\{t:x^*(t)=b_j\}}\omega(t)\,dt.
\]
Define
\begin{align*}
x'=x+\varepsilon\chi_{\{t:x(t)=a_i\}}
-\delta\chi_{\{t:x(t)=b_j\}},\\
\end{align*}
Since $\mu\{t:x(t)\in S'\}=0$, 
$a_{i}+\varepsilon\in S^{\prime}$,
$b_{j}-\delta\in S^{\prime}$, 
we have
$$(x')^*(t)=x^*(t)
+\varepsilon\chi_{\{t:x^{*}(t)=a_{i}\}}(t)
-\delta\chi_{\{t: x^{*}(t)=b_{j}\}}(t)$$
and
\[
\rho_{\varphi,\omega}(x')
=\rho_{\varphi,\omega}(x)=1.
\]
for $k$ sufficiently close to $1$ we have
\begin{equation*}
	\rho_{\varphi, \omega}(kx)=\rho_{\varphi, \omega}(kx)
\end{equation*}
Then $\|x^{\prime}\|_{\varphi, \omega}=\|x\|_{\varphi, \omega}$. 
Besides, by the choice of
$\varepsilon$ and $\delta$,
\begin{align*}
	f(x')-f(x)
	&=\int_{R^+}(x'(t)-x(t))v(t)\,dt\\
	&=\varepsilon\int_{\{t:x(t)=a_i\}}v(t)\,dt
	-\delta\int_{\{t:x(t)=b_j\}}v(t)\,dt\\
	&=\varepsilon\int_{\{t: x^{*}(t)=a_{i}\}}v^*(t)\,dt
	-\delta\int_{\{t:x^{*}(t)=b_j\}}v^*(t)\,dt\\
	&=\frac{\varepsilon p(a_i)}{k}
	\int_{\{t:x^{*}(t)=a_i\}}\omega(t)\,dt
	-\frac{\delta p(b_j)}{k}
	\int_{G(b_j)}\omega(t)\,dt\\
	&=0.
\end{align*}
Consequently, $f(x')=f(x)=1$.

This completes the proof of necessity.
A contradiction to the assumption that $x$ is an exposed point of $B(\Lambda_{\varphi, \omega})$.

\textit{Sufficiency.}

We will discuss in the following four cases.

\textbf{Case 1.}
$\rho_{\psi, \omega}(p_{-}(x^{*})\omega)<1$ and $\theta(x)=1$.

In this case, the supporting functionals of $x$ are in $\mathcal{M}_{\psi, \omega}^{o}\bigoplus F$, and have the form $f=L_{v}+s$. Let $\{r_{i}\}$ denote the discontinuous point of $p(t)$, and Let $e_{i}=\{ t\in R^{+}: x^{*}(t)=r_{i}\}$. Now we will discuss in 2 subcases. 

\textbf{Subcase 1}: $\mu \{t\in R^{+}:x(t)\in S^{\prime}\}=0$. Select $\varepsilon_{i}>0$ such that
\begin{equation*}
	p_{-}(x^{*}(t))+\varepsilon_{i}< p(x^{*}(t)), \mu-a.e.\; on \;e_{i}, i=1,2...
\end{equation*}
and 
\begin{equation*}
	\int_{R^{+}\backslash \cup_{i}e_{i}}\psi(p_{-}(x^{*}(t)))\omega(t)dt  +  \int_{\cup_{i}e_{i}}\psi(p_{-}(x^{*}(t)+\varepsilon_{i}))\omega(t)dt<1.
\end{equation*}
Let 
\begin{equation*}
	v(t)=p_{-}(x(t))\omega(\sigma(t))\chi_{R^{+}\backslash \sigma^{-1}(\cup_{i}e_{i})}+(p_{-}(x(t)+\varepsilon_{i}))\omega(\sigma(t))\chi_{\sigma^{-1}(\cup_{i}e_{i})}
\end{equation*}
Thus $P_{\psi, \omega}(v)<1$. Sicne $\theta(x)\neq 0$, from Hahn-Banach Theorem, there exists a singular functional $s\in F$ such that $s(x)=\|s\|$. Since $\frac{f}{\|f\|^{o}}\in Grad(x)$ where $f=L_{v}+s$, thus
\begin{equation*}
	\begin{aligned}
	\|f\|^{o}=f(x)
	&=<v, x>+s(x)\\
	&= P_{\psi, \omega}(v)+\rho_{\varphi, \omega}(y)+\|s\|^{o}\\
	&=P_{\psi, \omega}(v) +1 +\|s\|^{o}.
	\end{aligned}
\end{equation*}
If $\frac{f}{\|f\|^{o}}\in Grad(y)$, $y\in S(\Lambda_{\varphi, \omega})$. We have
\begin{equation*}
	\begin{aligned}
		\|f\|^{o}
		&=<v,y>+s(y)\\
		&\leq \int_{R^{+}\backslash \sigma^{-1}(cup_{i}e_{i})}\psi(p_{-}(x))\omega(\sigma(t))+\int_{\sigma^{-1}(\cup_{i}e_{i})}\psi(p_{-}(x(t)+\varepsilon_{i}))\omega(\sigma(t))dt+\rho_{\varphi, \omega}(y)+\|s\|^{o}\\
		&=P_{\psi, \omega}(v)+1+\|s\|^{o}
	\end{aligned}
\end{equation*}
Then
\begin{equation*}
	\begin{aligned}
		p_{-}(y(t)&\leq p_{-}(x(t))\leq p(y(t)), a.e, on\; R^{+}\backslash \sigma^{-1}(\cup_{i}e_{i}),\\
		p_{-}(y(t))&\leq p_{-}(x(t))+\varepsilon_{i}\leq p(y(t)), a.e. on\; \sigma^{-1}(e_{i})
		\end{aligned}
\end{equation*}

In this case, for a.e. 
$t\in R^{+}\backslash \sigma^{-1}(\cup_{i}e_{i})$,
we have
$x(t)\in S\backslash (A^{\prime}\cup B^{\prime})$
or $x(t)\in A^{\prime}\cup B^{\prime}$.

If $x(t)\in S\backslash (A^{\prime}\cup B^{\prime})$,
then $|y(t)|=x(t)$.
In fact, if $|y(t)|>x(t)$, then we have
$p_{-}(|y(t)|)>p(x(t))=p_{-}(x(t))$, 
a contradiction.
If $|y(t)|<x(t)$, then
$p(|y(t)|)<p_{-}(x(t))$,
a contradiction.
Therefore, $|y(t)|=x(t)$.

If $x(t)\in A^{\prime}$, then $|y(t)|\geq x(t)$.
Otherwise, if $|y(t)|<x(t)$, since $x(t)$ is
the left endpoint of a maximal affine interval
of $\varphi$ and $p_{-}(x(t))=p(x(t))$,
we have
$p(|y(t)|)<p_{-}(x(t))$.
a contradiction.
Similarly, we can prove that $|y(t)|\leq x(t)$
whenever $x(t)\in B^{\prime}$.

Since $\rho_{\varphi, \omega}(x)=\rho_{\varphi, \omega}(y)=1$, and from condition (4), $\mu E_{1}\cdot \mu E_{2}=0$, we can obtain $|y(t)|=x(t)$. Since $v\geq 0$, $\int_{R^{+}}v(t)y(t)dt=\int_{R^{+}}|v(t)y(t)|dt$ then $x(t)=y(t)$ a.e.

\textbf{Subcase 2.}
Assume that there exists $c\in S'$ such that
\[
\mu\{t\in\mathbb R_+:
x(t)\in(S'\setminus\{c\})\cup A'\cup B'\}=0,
\]
and $\omega$ is not constant a.e. on
\[
J=\{t\in\mathbb R_+:x^*(t)=c\}=(a,b).
\]
Since $c\in S'$, we have $p_-(c)=p(c)$.
Define
\[
v^*(t)=
\begin{cases}
	\displaystyle
	\frac{p(c)}{b-a}\int_a^b\omega(s)\,ds,
	& t\in(a,b),\\[8pt]
	(p_-(u_i)+\varepsilon_i)\omega(t),
	& t\in e_i,\\[4pt]
	p_-(x^*(t))\omega(t),
	& \text{otherwise}.
\end{cases}
\]
Since $\theta(x)<1$, there exists a singular functional $s$ such that $s(x)=\|s\|^{o}$.  
Since $x^*(t)=c$ on $(a,b)$, we have
\[
\begin{aligned}
	\int_a^b x^*(t)v^*(t)\,dt
	&=\frac{cp(c)}{b-a}
	\int_a^b\omega(s)\,ds\int_a^b dt\\
	&=cp(c)\int_a^b\omega(t)\,dt\\
	&=\int_a^b
	[\varphi(c)+\psi(p(c))]\omega(t)\,dt.
\end{aligned}
\]
Moreover, by the definition of $v^*$,
\[
p_-(x^*(t))
\leq\frac{v^*(t)}{\omega(t)}
\leq p(x^*(t))
\quad\text{a.e. on }\mathbb R_+\setminus(a,b).
\]
Let $v(t)=v^{*}(\sigma(t))$, Obviously, $f=L_{v}+s$ is the supporting functional of $x$. by Young's equality and condition (2),
\begin{equation}
	\label{eq:lux_case2_x}
	\begin{aligned}
		f(x)=L_v(x)+s(x)
		&=\int_{\mathbb R_+}x(t)v(t)\,dt+\|s\|^{o}\\
		&=\int_{\mathbb R_+}x^*(t)v^*(t)\,dt+\|s\|^{o}\\
		&=\rho_{\varphi,\omega}(x)
		+\int_{\mathbb R_+\setminus(a,b)}
		\psi\left(\frac{v^*(t)}{\omega(t)}\right)
		\omega(t)\,dt+\psi(p(c))\int_a^b\omega(t)\,dt+\|s\|^{o}\\
		&=1+
		\int_{\mathbb R_+\setminus(a,b)}
		\psi\left(\frac{v^*(t)}{\omega(t)}\right)
		\omega(t)\,dt+\psi(p(c))\int_a^b\omega(t)\,dt+\|s\|^{o}
		<\infty.
	\end{aligned}
\end{equation}
For any $y\in B(\Lambda_{\varphi,\omega})$,
by Chebyshev's integral inequality, we have
\begin{equation}
	\label{eq:lux_case2_chebyshev}
	\frac{1}{b-a}
	\int_a^b y^*(t)\,dt
	\int_a^b\omega(t)\,dt
	\leq\int_a^b y^*(t)\omega(t)\,dt.
\end{equation}
By the Hardy--Littlewood inequality,
(\ref{eq:lux_case2_chebyshev}) and Young's
inequality, we obtain
\begin{equation}
	\label{eq:lux_case2_inequality}
	\begin{aligned}
		f(y)=L_v(y)+s(y)
		&\leq\int_{\mathbb R_+}|y(t)|v(t)\,dt+\|s\|^{o}  \\
		&\leq\int_{\mathbb R_+}y^*(t)v^*(t)\,dt+\|s\|^{o}\\
		&=\int_{\mathbb R_+\setminus(a,b)}
		y^*(t)v^*(t)\,dt+\frac{p(c)}{b-a}\int_a^b y^*(t)\,dt
		\int_a^b\omega(t)\,dt+\|s\|^{o}\\
		&\leq\int_{\mathbb R_+\setminus(a,b)}
		y^*(t)v^*(t)\,dt+p(c)\int_a^b y^*(t)\omega(t)\,dt+\|s\|^{o}\\
		&\leq\rho_{\varphi,\omega}(y)
		+\int_{\mathbb R_+\setminus(a,b)}
		\psi\left(\frac{v^*(t)}{\omega(t)}\right)
		\omega(t)\,dt+\psi(p(c))\int_a^b\omega(t)\,dt+\|s\|^{o}\\
		&\leq 1+
		\int_{\mathbb R_+\setminus(a,b)}
		\psi\left(\frac{v^*(t)}{\omega(t)}\right)
		\omega(t)\,dt+\psi(p(c))\int_a^b\omega(t)\,dt+\|s\|^{o}\\
		&=L_v(x)+\|s\|^{o}.
	\end{aligned}
\end{equation}

Suppose that $\frac{L_v}{\|L_v\|}\in\operatorname{Grad}(y),\; y\in S(\Lambda_{\varphi,\omega})$. 
Then equality holds throughout in
(\ref{eq:lux_case2_inequality}).
In particular,
\[
\rho_{\varphi,\omega}(y)
=\rho_{\varphi,\omega}(x)=1.
\]
and
\[
\frac{1}{b-a}
\int_a^b y^*(t)\,dt
\int_a^b\omega(t)\,dt
=\int_a^b y^*(t)\omega(t)\,dt.
\]
Since $y^*$ and $\omega$ are non-increasing
and $\omega$ is not constant a.e. on $(a,b)$,
by the equality condition in Chebyshev's
integral inequality, there exists $d\geq 0$
such that
\begin{equation}
	\label{eq:lux_case2_constant}
	y^*(t)=d
	\quad\text{a.e. on }(a,b).
\end{equation}
Moreover, by Young's equality, we have
\begin{equation}
	\label{eq:lux_case2_young}
	p_-(y^*(t))
	\leq\frac{v^*(t)}{\omega(t)}
	\leq p(y^*(t))
	\quad\text{a.e. on }\mathbb R_+\setminus(a,b).
\end{equation}
For a.e. $t\in e_i$, by the definition of $v^*$
and the choice of $\varepsilon_i$,
\[
p_-(x^*(t))
<\frac{v^*(t)}{\omega(t)}
<p(x^*(t)).
\]
If $y^*(t)<x^*(t)$ on some $e_{i}$, then by
(\ref{eq:lux_case2_young}) and the monotonicity
of $p$, we have
\[
\frac{v^*(t)}{\omega(t)}
\leq p(y^*(t))
\leq p_-(x^*(t))
<\frac{v^*(t)}{\omega(t)},
\]
a contradiction.
Similarly, if $y^*(t)>x^*(t)$, then
\[
\frac{v^*(t)}{\omega(t)}
\geq p_-(y^*(t))
\geq p(x^*(t))
>\frac{v^*(t)}{\omega(t)},
\]
a contradiction.
Hence
\[
y^*(t)=x^*(t)
\quad\text{a.e. on }\bigcup_i e_i.
\]

For a.e. $t\in\mathbb R_+\setminus
((a,b)\cup\bigcup_i e_i)$, we will consider $x^{*}(t)\in S\backslash (A^{\prime}\cup B^{\prime})$ or $x^{*}(t)\in A^{\prime}\cup B^{\prime}$. Use the same way of subcase 1 we have
\begin{equation*}\label{121501}
	y^{*}(t)=x^{*}(t) \;a.e.\; on\; R_+\setminus
	((a,b)\cup\bigcup_i e_i).
\end{equation*}
By (\ref{eq:lux_case2_constant}), (\ref{121501}) and
$\rho_{\varphi,\omega}(y)
=\rho_{\varphi,\omega}(x)=1$, we have
\[
\begin{aligned}
	0
	&=\rho_{\varphi,\omega}(y)
	-\rho_{\varphi,\omega}(x)\\
	&=\int_{\mathbb R_+}
	[\varphi(y^*(t))-\varphi(x^*(t))]
	\omega(t)\,dt\\
	&=\int_a^b
	[\varphi(d)-\varphi(c)]\omega(t)\,dt\\
	&=[\varphi(d)-\varphi(c)]
	\int_a^b\omega(t)\,dt.
\end{aligned}
\]
Since $\varphi$ is strictly increasing
and $\omega>0$, we obtain $d=c$.
Therefore,
\begin{equation}
	\label{eq:lux_case2_rearrangement}
	y^*(t)=x^*(t)
	\quad\text{a.e. on }\mathbb R_+.
\end{equation}

Finally, we show that
$|y(t)|=x(t)$ a.e. on $\mathbb R_+$.
By equality in (\ref{eq:lux_case2_inequality}),
we have
\[
\int_{\mathbb R_+}|y(t)|v(t)\,dt
=\int_{\mathbb R_+}y^*(t)v^*(t)\,dt.
\]
By the equality condition in the Hardy--Littlewood
inequality,
\[
(|y(s)|-|y(t)|)(v(s)-v(t))\geq 0
\]
for a.e. $(s,t)\in\mathbb R_+\times\mathbb R_+$.
Since
\[
x(s)>x(t)\Longrightarrow v(s)>v(t),
\]
we obtain
\[
(x(s)-x(t))(|y(s)|-|y(t)|)\geq 0
\]
for a.e. $(s,t)\in\mathbb R_+\times\mathbb R_+$.
Moreover, by (\ref{eq:lux_case2_rearrangement}),
$x$ and $|y|$ are equimeasurable.
Since
\[
\mu\{t\in\mathbb R_+:x(t)>\lambda\}<\infty
\]
for every $\lambda>0$, it follows from
Lemma \ref{lem:correlated} that
\[
|y(t)|=x(t)
\quad\text{a.e. on }\mathbb R_+.
\]

\end{proof}
\subsubsection{Exposed point in $\Lambda_{\varphi, \omega}^{o}$}
\begin{theorem}\label{thm:exposed_orlicz_norm}
Let $\varphi$ be an $N$-function and $\omega$ be a
non-increasing weight. Assume that
$x=x^*\circ\sigma\in S(\Lambda^o_{\varphi,\omega})$.
Then $x$ is an exposed point of
$B(\Lambda^o_{\varphi,\omega})$ if and only if
one of the following holds:

(I) $K(x)$ is not a singleton,
$x=c\chi_A$ for some $c>0$ and
$0<\mu A<\infty$, and $\omega$ is not constant
a.e. on $(0,\mu A)$.

(II) $K(x)=\{k\}$ and the following conditions hold:

(1) $\mu\{t\in R^+:kx(t)\in S'\}=0$.

(2) $\mu\{t\in R^+:kx^*(t)\in A'\cup B'\}=0$.

(3) If $P_{\psi,\omega}(p_-(kx^*)\omega)=1$,
then
\[
\mu\{t\in R^+:kx^*(t)\in B\}=0.
\]
If $\theta(kx)<1$ and
$P_{\psi,\omega}(p(kx^*)\omega)=1$, then
\[
\mu\{t\in R^+:kx^*(t)\in A\}=0.
\]
\end{theorem}

\begin{proof}
\textit{Necessity.}
Suppose that $x$ is an exposed point.
If $K(x)$ is not a singleton, choose
$k_1,k_2\in K(x)$ with $k_1<k_2$.
then

\begin{equation*}
	\begin{aligned}
		\|x\|_{\varphi, \omega}^{o}
		&=\inf_{k>0}\frac{1}{k}\left( 1+\rho_{\varphi, \omega}(kx) \right)\\
		&\leq\frac{2}{k_{1}+k_{2}}(1+\rho_{\varphi, \omega}(\frac{k_{1}+k{2}}{2}\cdot x))\\
		&\leq \frac{1}{k_{1}+k_{2}}( 1+\rho_{\varphi, \omega}(k_{1}x))+\frac{1}{k_{1}+k_{2}}(1+\rho_{\varphi, \omega}(k_{2}x) )\\
		&=\frac{k_{1}}{k_{1}+k_{2}}\|x\|_{\varphi, \omega}^{o}+\frac{k_{2}}{k_{1}+k_{2}}\|x\|_{\varphi, \omega}^{o}\\
		&=1
	\end{aligned}
\end{equation*}
Consequently,
\[
\varphi\left(\frac{k_1+k_2}{2}x^*(t)\right)
=\frac{\varphi(k_1x^*(t))
+\varphi(k_2x^*(t))}{2}
\quad\text{a.e.}
\]
Thus $\varphi$ is affine on
$[k_1x^*(t),k_2x^*(t)]$
a.e. on $\operatorname{supp}x^*$.

If $x$ is not constant on its support,
choose $k=(k_1+k_2)/2$ and $0<a<b$
in the interior of an affine interval
of $\varphi$ such that
\[
\mu\{t\in\mathbb R_+:a<kx(t)<b\}>0,
\qquad
\mu\{t\in\mathbb R_+:kx(t)>0,\ kx(t)\notin(a,b)\}>0.
\]
Choose $0<\varepsilon<(b-a)^{-1}$.
Define
\[
g_1(t)=
\begin{cases}
t+\varepsilon(t-a)(b-t),&a<t<b,\\
t,&\text{otherwise},
\end{cases}
\quad
g_2(t)=
\begin{cases}
t-\varepsilon(t-a)(b-t),&a<t<b,\\
t,&\text{otherwise}.
\end{cases}
\]
Let
\begin{equation}\label{121801}
\begin{aligned}
x'&=\frac{g_1(kx)}{k}
=x+\frac{\varepsilon}{k}(kx-a)(b-kx)
\chi_{\{t:a<kx(t)<b\}},\\
x''&=\frac{g_2(kx)}{k}
=x-\frac{\varepsilon}{k}(kx-a)(b-kx)
\chi_{\{t:a<kx(t)<b\}}.
\end{aligned}
\end{equation}
Since $0<\varepsilon<1/(b-a)$, we have
\[
g_1'(t)=1+\varepsilon(a+b-2t)>0,\qquad
g_2'(t)=1-\varepsilon(a+b-2t)>0,
\quad a<t<b.
\]
Moreover, $g_1(a)=g_2(a)=a$ and
$g_1(b)=g_2(b)=b$. Thus both $g_1$ and $g_2$
are strictly increasing on $R^+$. Consequently,
\begin{align*}
(kx')^*
&=g_1(kx^*)=kx^*+\varepsilon(kx^*-a)(b-kx^*)
\chi_{\{t:a<kx^*(t)<b\}},\\
(kx'')^*
&=g_2(kx^*)=kx^*-\varepsilon(kx^*-a)(b-kx^*)
\chi_{\{t:a<kx^*(t)<b\}}.
\end{align*}
Since $\varphi$ is affine on $(a,b)$ and
$g_1(t)+g_2(t)=2t$, we have
\begin{align*}
\rho_{\varphi,\omega}(kx')
+\rho_{\varphi,\omega}(kx'')
&=\int_{R^+}
\left[\varphi(g_1(kx^*(t)))+
\varphi(g_2(kx^*(t)))\right]\omega(t)\,dt\\
&=2\int_{R^+}\varphi(kx^*(t))\omega(t)\,dt\\
&=2\rho_{\varphi,\omega}(kx).
\end{align*}
Since $\varphi$ is affine on $(a,b)$ and
\[
(kx')^*+(kx'')^*=2kx^*,
\]
we have
\begin{align*}
\rho_{\varphi,\omega}(kx')
+\rho_{\varphi,\omega}(kx'')
&=\int_{R^+}\left[
\varphi((kx')^*(t))+
\varphi((kx'')^*(t))
\right]\omega(t)\,dt\\
&=2\int_{R^+}\varphi(kx^*(t))\omega(t)\,dt\\
&=2\rho_{\varphi,\omega}(kx).
\end{align*}
Hence
\begin{align*}
2
&\leq \|x'\|^o_{\varphi,\omega}
+\|x''\|^o_{\varphi,\omega}\\
&\leq
\frac{2+\rho_{\varphi,\omega}(kx')
+\rho_{\varphi,\omega}(kx'')}{k}\\
&=2.
\end{align*}
Since $x=(x'+x'')/2$ and
\[
\frac{x'}{\|x'\|^o_{\varphi,\omega}}
\ne
\frac{x''}{\|x''\|^o_{\varphi,\omega}},
\]
this contradicts the assumption that
$x$ is an exposed point since an exposed point is an extreme point.
Therefore $x=c\chi_A$, where
$c>0$ and $0<\mu A<\infty$.
If $\omega$ is constant a.e. on $(0,\mu A)$,
choose disjoint measurable sets $A_1,A_2$
such that
\[
A_1\cup A_2=A,\qquad
\mu A_1=\mu A_2=\frac{\mu A}{2}.
\]
Since $\varphi$ is affine on $[k_{1}c, k_{2}c]$ where $k_{1}<k_{2}$ and $k_{1}, k_{2}\in K(x)$.  
Choose $k\in\operatorname{int}K(x)$
and $\varepsilon>0$ sufficiently small such that $\varphi$ is affine on
$[k(c-\varepsilon),k(c+\varepsilon)]$.
Define
\begin{equation*}
\begin{aligned}
x'&=x+\varepsilon\chi_{A_1}
-\varepsilon\chi_{A_2},\\
x''&=x-\varepsilon\chi_{A_1}
+\varepsilon\chi_{A_2}.
\end{aligned}
\end{equation*}
Obviously, 
\[
x^{\prime}+x^{\prime \prime}=2x, 
\]
We have
\begin{equation*}
\begin{aligned}
\rho_{\varphi,\omega}(kx')
=\rho_{\varphi,\omega}(kx'')
=\rho_{\varphi,\omega}(kx),
\end{aligned}
\end{equation*}
so
\[
\|x'\|^o_{\varphi,\omega}=\|x\|_{\varphi, \omega}^{o},\qquad
\|x''\|^o_{\varphi,\omega}=\|x\|_{\varphi, \omega}^{o}.
\]
a contradiction. Thus (I) is necessary.

Now suppose that $K(x)=\{k\}$.

\textbf{Necessity of (1): }
If $\mu\{t:kx(t)\in S'\}>0$ and $x$ is not constant
on its support, we construct $x^{\prime}$ and
$x^{\prime\prime}$ as (\ref{121801}) and obtain a contradiction.

\textbf{Necessity of (2): }
Let $f=L_v+s$ expose $x$, with
$\|f\|=f(x)=1$.
Necessarily $v\ne0$, since otherwise
$f$ also attains its norm at
$x-x\chi_G\ne x$ for a suitable measurable
set $G$ of finite positive measure.
By theorem \ref{NormattainOrlicznorm}
and Young's equality,
\begin{gather}
P_{\psi,\omega}(v)+\|s\|=1,\qquad
s(kx)=\|s\|,\\
\int_{R^+}xv\,dt
=\int_{R^+}x^*v^*\,dt,\\
p_-(kx^*)\leq
\frac{v^*}{\omega^{v^*}}
\leq p(kx^*)\quad\text{a.e.},\\
\int_{R^+}\varphi(kx^*)\omega^{v^*}\,dt
=\int_{R^+}\varphi(kx^*)\omega\,dt.\label{121901}
\end{gather}

Since $\omega^{v^*}\prec\omega$, the function
\[
H(r)=\int_0^r
\big(\omega(t)-\omega^{v^*}(t)\big)\,dt
\]
is nonnegative and continuous on $[0,\infty)$.
Moreover, by Tonelli's theorem,
\begin{align*}
	0
	&=\int_{\mathbb R_+}\varphi(kx^*)
	(\omega-\omega^{v^*})\,dt\\
	&=\int_0^\infty
	H\left(\mu\{t:\varphi(kx^*(t))>\lambda\}\right)
	\,d\lambda.
\end{align*}
Consequently,
\[
H\left(\mu\{t:\varphi(kx^*(t))>\lambda\}\right)
=0
\quad\text{for a.e. }\lambda>0.
\]
For any $u>0$, choose $\lambda_n\downarrow\varphi(u)$
such that the preceding equality holds for every $n$.
By the strict monotonicity of $\varphi$ and the
continuity of $H$, we obtain
\[
H\left(\mu\{t:kx^*(t)>u\}\right)=0.
\]
Similarly, taking $0<u_n\uparrow u$ and using
the continuity of $H$, we obtain
\[
H\left(\mu\{t:kx^*(t)\geq u\}\right)=0.
\]
Hence
\begin{align}
	\int_0^{\mu\{t:kx^*(t)>u\}}\omega^{v^*}\,dt
	&=\int_0^{\mu\{t:kx^*(t)>u\}}\omega\,dt,
	\notag\\
	\int_0^{\mu\{t:kx^*(t)\geq u\}}\omega^{v^*}\,dt
	&=\int_0^{\mu\{t:kx^*(t)\geq u\}}\omega\,dt,
	\quad u>0.
	\label{eq:exposed_orlicz_superlevel_identity}
\end{align}

For every non-decreasing $h$ with $h(0)=0$,
the Hardy--Littlewood equality and \eqref{eq:exposed_orlicz_superlevel_identity} give
\begin{equation}\label{121902}
\int_{R^+}h(kx)v\,dt
=\int_{R^+}h(kx^*)v^*\,dt
\end{equation}
and
\[
\int_{R^+}\varphi(h(kx^*))\omega^{v^*}\,dt
=\int_{R^+}\varphi(h(kx^*))\omega\,dt.
\]

If $\mu\{t:kx^*(t)=b_i\}>0$
for some $b_i\in B'$, choose
$\varepsilon>0$ sufficiently small
and define

\[
kx'=
\begin{cases}
b_i-\varepsilon,
&b_i-\varepsilon<kx\leq b_i,\\
kx,&\text{otherwise}.
\end{cases}
\]
Since 
\[
p_-(k(x')^*(t))
\leq \frac{v^*(t)}{\omega^{v^*}(t)}
\leq p(k(x')^*(t))
\quad\text{a.e. on }R^+.
\]

By \eqref{eq:exposed_orlicz_superlevel_identity}, (\ref{121902})
and the Hardy--Littlewood equality,
\begin{align*}
	kf(x')
	&=\int_{R^+}kx'v\,dt+s(kx')\\
	&=\int_{R^+}(kx')^*v^*\,dt+s(kx').
\end{align*}
Therefore
\[
f(x')=
\frac{1+\rho_{\varphi,\omega}(kx')}{k}
=\|x'\|^o_{\varphi,\omega}.
\]

By \eqref{eq:exposed_orlicz_superlevel_identity},
(\ref{121902}) and the fact that
$P_{\psi,\omega}(v)+\|s\|=1$, 
we obtain
\begin{align*}
k\|x^{\prime}\|_{\varphi, \omega}^{o}=	kf(x')
	&=\int_{R^+}kx'v\,dt+s(kx')\\
	&=\int_{R^+}(kx')^*v^*\,dt+s(kx')\\
	&=\int_{R^+}
	\varphi((kx')^*)\omega^{v^*}\,dt\\
	&\quad+\int_{R^+}
	\psi\left(\frac{v^*}{\omega^{v^*}}\right)
	\omega^{v^*}\,dt+s(kx')\\
	&=\rho_{\varphi,\omega}(kx')
	+P_{\psi,\omega}(v)+s(kx')\\
	&=\rho_{\varphi,\omega}(kx')
	+P_{\psi,\omega}(v)+\|s\|\\
	&=1+\rho_{\varphi,\omega}(kx')\\
	&\geq  k \|x^{\prime}\|_{\varphi, \omega}^{o}
\end{align*}
which implies that $k\in K(x')$, and $f=L_{v}+s$ is the supporting functional of $\frac{x^{\prime}}{\|x\|_{\varphi, \omega}^{o}}$. a contradiction to the assumption that $x$ is an exposed point of $B(\Lambda_{\varphi, \omega}^{o})$.

As $K(x)=\{k\}$,
\[
\frac{x'}{\|x'\|^o_{\varphi,\omega}}\ne x,
\]
contradicting that $f$ exposes $x$.
The case $a_i\in A'$ follows from
\[
kx'=
\begin{cases}
a_i+\varepsilon,
&a_i\leq kx<a_i+\varepsilon,\\
kx,&\text{otherwise}.
\end{cases}
\]
Thus (2) holds.

\textbf{Necessity of (3)}

If $P_{\psi,\omega}(p_-(kx^*)\omega)=1$,
by \eqref{eq:exposed_orlicz_superlevel_identity}, \eqref{eq:exposed_orlicz_superlevel_identity} and the monotonicity of $\psi$,
\begin{align*}
  1=&\int_{R^+}\psi(p_-(kx^*))\omega\,dt\\
	&=\int_0^\infty
	\int_{\{t:\psi(p_-(kx^*(t)))>\lambda\}}
	\omega\,dt\,d\lambda\\
	&=\int_0^\infty
	\int_{\{t:\psi(p_-(kx^*(t)))>\lambda\}}
	\omega^{v^*}\,dt\,d\lambda\\
	&=\int_{R^+}\psi(p_-(kx^*))\omega^{v^*}\,dt\\
&\leq\int_{R^+}
\psi\left(\frac{v^*}{\omega^{v^*}}\right)
\omega^{v^*}\,dt\\
&=P_{\psi,\omega}(v)\\
&\leq1.
\end{align*}
Hence $s=0$ and
\[
\frac{v^*}{\omega^{v^*}}
=p_-(kx^*)\quad\text{a.e. on }
\operatorname{supp}x^*.
\]

If $\mu\{t:kx^*(t)=b_i\}>0$
for some $b_i\in B$, choose
$0<\varepsilon<b_i-a_i$ and define
\[
kx'(t)=
\begin{cases}
	b_i-\varepsilon,
	&b_i-\varepsilon<kx(t)\leq b_i,\\
	kx(t),&\text{otherwise}.
\end{cases}
\]
Therefore there exists a decreasing function such that $kx^{\prime}=h(kx)$ and 
\[
(kx^{\prime})^{*}=(h(kx))^{*}=h(kx^{*})=
\begin{cases}
	b_i-\varepsilon,
	&b_i-\varepsilon<kx^*(t)\leq b_i,\\
	kx^*(t),&\text{otherwise}.
\end{cases}
\]
Since $\varphi$ is affine on $[a_i,b_i]$, on the set
$\{t:b_i-\varepsilon<kx^*(t)\leq b_i\}$,
we have
\begin{align*}
	\frac{v^*(t)}{\omega^{v^*}(t)}
	&=p_-(kx^*(t))\\
	&=p_-(b_i)\\
	&=p_-(b_i-\varepsilon)\\
	&=p(b_i-\varepsilon).
\end{align*}
Consequently,
\[
p_-(k(x')^*(t))
\leq\frac{v^*(t)}{\omega^{v^*}(t)}
\leq p(k(x')^*(t))
\quad\text{a.e. on }R^+.
\]
By Young's equality, the Hardy--Littlewood equality
and \eqref{eq:exposed_orlicz_superlevel_identity},
we obtain
\begin{align*}
	kf(x')
	&=\int_{R^+}kx'v\,dt\\
	&=\int_{R^+}(kx')^*v^*\,dt\\
	&=\int_{R^+}
	\varphi((kx')^*)\omega^{v^*}\,dt+\int_{R^+}
	\psi\left(\frac{v^*}{\omega^{v^*}}\right)
	\omega^{v^*}\,dt\\
	&=\rho_{\varphi,\omega}(kx')
	+P_{\psi,\omega}(v)\\
	&=1+\rho_{\varphi,\omega}(kx').
\end{align*}
The last equality follows from
$P_{\psi,\omega}(v)=1$.

Since $\|f\|=1$, we have
\[
\frac{1+\rho_{\varphi,\omega}(kx')}{k}
=f(x')
\leq\|x'\|^o_{\varphi,\omega}
\leq\frac{1+\rho_{\varphi,\omega}(kx')}{k}.
\]
Therefore,
\[
f(x')=\|x'\|^o_{\varphi,\omega}
=\frac{1+\rho_{\varphi,\omega}(kx')}{k},
\]
which implies that $k\in K(x')$.
Since $K(x)=\{k\}$ and $x'\ne x$,
However,
\[
f\left(\frac{x'}{\|x'\|^o_{\varphi,\omega}}\right)
=1=f(x),
\]
which contradicts the assumption that $f$ exposes $x$.
Thus
\[
\mu\{t\in R^+:kx^*(t)\in B\}=0.
\]

Thus
\[
\mu\{t\in R^+:kx^*(t)\in B\}=0.
\]

If $\theta(kx)<1$, then $s=0$.
If also $P_{\psi,\omega}(p(kx^*)\omega)=1$,
we have
\begin{align*}
1
&=P_{\psi,\omega}(v)\\
&=\int_{R^+}
\psi\left(\frac{v^*}{\omega^{v^*}}\right)
\omega^{v^*}\,dt\\
&\leq\int_{R^+}
\psi(p(kx^*))\omega^{v^*}\,dt\\
&=\int_{R^+}\psi(p(kx^*))\omega\,dt=1.
\end{align*}
Hence
\[
\frac{v^*}{\omega^{v^*}}
=p(kx^*)\quad\text{a.e. on }
\operatorname{supp}x^*.
\]
If $\mu\{t:kx^*(t)=a_i\}>0$
for some $a_i\in A$, choose
$0<\varepsilon<b_i-a_i$ and define
\[
kx'(t)=
\begin{cases}
	a_i+\varepsilon,
	&a_i\leq kx(t)<a_i+\varepsilon,\\
	kx(t),&\text{otherwise}.
\end{cases}
\]
Arguing as above, we obtain the same contradiction.
Hence $\mu\{t:kx^*(t)\in A\}=0$.
This completes the proof of the necessity of (3).

xxxxxxxxxxxxxxxxxxx
xxxxxxxxxxxxxxxxxxx

\textsl{Sufficiency.}
Suppose first that (I) holds.
Put $m=\mu A$.
Choose $k_1<k_2$ in $K(x)$.
Then $\varphi$ is affine on
$[k_1c,k_2c]$.
Let $q$ be its slope.
Since
\[
\frac{1+\varphi(kc)W(\mu A)}{k}=1
\quad(k_1\leq k\leq k_2),
\]
we obtain
\[
\psi(p(kc))W(\mu A)=1,\qquad cp(kc)W(\mu A)=1.
\]
Define
\[
f(y)=\frac{p(kc)W(\mu A)}{\mu A}\int_A y(t)\,dt.
\]
For any $y\in\Lambda^o_{\varphi,\omega}$
and $\lambda>0$ with
$\rho_{\varphi,\omega}(\lambda y)<\infty$,
the Hardy--Littlewood inequality,
Chebyshev's integral inequality,
and Young's inequality give
\begin{align*}
f(y)
&\leq\frac{p(kc)W(\mu A)}{\mu A}\int_{0}^{\mu A} y^*(t)\,dt\\
&\leq p(kc)\int_0^{\mu A} y^*(t)\omega(t)\,dt\\
&\leq\frac1\lambda
\left(\rho_{\varphi,\omega}(\lambda y)
+\psi(p(kc))W(\mu A)\right)\\
&=\frac{1+\rho_{\varphi,\omega}(\lambda y)}
{\lambda}.
\end{align*}
Thus $\|f\|\leq1$ and
\[
f(x)=cp(kc)W(\mu A)=1.
\]
If $f(y)=1=\|y\|^o_{\varphi,\omega}$,

To show that $f$ exposes $x$, let
$y\in S(\Lambda_{\varphi,\omega}^{o})$
satisfy $f(y)=1$.
Taking $k_y\in K(y)$, we have
\begin{align*}
	1=f(y)
	&=\frac{p(kc)W(\mu A)}{\mu A}
	\int_A y(t)\,dt\\
	&\leq\frac{p(kc)W(\mu A)}{\mu A}
	\int_0^{\mu A}y^*(t)\,dt\\
	&\leq p(kc)\int_0^{\mu A}y^*(t)\omega(t)\,dt\\
	&\leq\frac{1}{k_y}
	\left(
	\int_0^{\mu A}\varphi(k_yy^*(t))\omega(t)\,dt
	+\psi(p(kc))W(\mu A)
	\right)\\
	&\leq\frac{1+\rho_{\varphi,\omega}(k_yy)}{k_y}\\
	&=\|y\|_{\varphi,\omega}^{o}=1.
\end{align*}
Hence equality holds in all the above inequalities.
In particular,
\[
\frac{W(\mu A)}{\mu A}
\int_0^{\mu A}y^*(t)\,dt
=\int_0^{\mu A}y^*(t)\omega(t)\,dt.
\]
Since $\omega$ is not constant a.e. on $(0,\mu A)$,
equality in Chebyshev's inequality implies that
$y^*$ is constant a.e. on $(0,\mu A)$.
xxxxxx ref xxxxxx

Moreover,
\[
\int_0^{\mu A}\varphi(k_yy^*(t))\omega(t)\,dt
=\rho_{\varphi,\omega}(k_yy),
\]
which implies that
\[
\int_{\mu A}^{\infty}
\varphi(k_yy^*(t))\omega(t)\,dt=0.
\]
Consequently,
\[
y^*(t)=0
\quad\text{a.e. on }(\mu A,\infty).
\]
Since
\[
\frac{p(kc)W(\mu A)}{\mu A}
\int_0^{\mu A}y^*(t)\,dt=1
\]
and
\[
cp(kc)W(\mu A)=1,
\]
we obtain
\[
\frac{1}{\mu A}
\int_0^{\mu A}y^*(t)\,dt=c.
\]
Therefore,
\[
y^*=c\chi_{(0,\mu A)}=x^*.
\]
Furthermore, equality in the first inequality gives
\[
\int_A y(t)\,dt
=\int_0^{\mu A}y^*(t)\,dt
=c\mu A.
\]
Then it is obviously
\[
y=c\chi_A=x.
\]
Therefore, $f$ exposes $x$.

Now suppose that (II) holds.
We will discuss in the four following cases.

\textsl{Case 1.}
If $P_{\psi,\omega}(p_-(kx^*)\omega)=1$,
choose
\[
v(t)=p_-(kx(t))\omega(\sigma(t)),
\qquad s=0.
\]

\textsl{Case 2.}
Suppose that $P_{\psi,\omega}(p_-(kx^*)\omega)<1$
and $\theta(kx)=1$.

Let $\{r_i\}$ be the set of discontinuity points of $p$
and put
\[
e_i=\{t\in R^+:kx^*(t)=r_i\}.
\]
Select $\varepsilon_i>0$ such that
\[
p_-(r_i)+\varepsilon_i<p(r_i),\qquad i=1,2,\ldots,
\]
and
\[
\begin{aligned}
	\int_{R^+\setminus\bigcup_i e_i}
	\psi(p_-(kx^*(t)))\omega(t)\,dt+\sum_i\int_{e_i}
	\psi(p_-(r_i)+\varepsilon_i)\omega(t)\,dt<1.
\end{aligned}
\]
Define
\[
v^*(t)=
\begin{cases}
	(p_-(r_i)+\varepsilon_i)\omega(t),
	& t\in e_i,\\[4pt]
	p_-(kx^*(t))\omega(t),
	& t\in R^+\setminus\bigcup_i e_i,
\end{cases}
\]
The definition of $v^*$ is well-defined since the
function on the right-hand side is non-increasing. Besides, we can also prove $\omega^{v^{*}}=\omega$. 
Let
\[
v(t)=v^*(\sigma(t)).
\]
Consequently,
\[
P_{\psi,\omega}(v)
=\int_{R^+}
\psi\left(\frac{v^*(t)}{\omega(t)}\right)
\omega(t)\,dt<1.
\]
Since $\theta(kx)=1$, choose a singular functional
$s\in F$ satisfying
\[
s(kx)=\|s\|=1-P_{\psi,\omega}(v).
\]

\textsl{Case 3.}
If $\theta(kx)<1$ and
$P_{\psi,\omega}(p(kx^*)\omega)=1$,
choose
\[
v(t)=p(kx(t))\omega(\sigma(t)),
\qquad s=0.
\]

\textsl{Case 4.}
Otherwise, we have
\[
P_{\psi,\omega}(p_-(kx^*)\omega)<1
<P_{\psi,\omega}(p(kx^*)\omega)
\]
and $\theta(kx)<1$.
Let $r_i$ and $e_i$ be defined as in Case 2.
Choose $\varepsilon_i>0$ such that
\[
p_-(r_i)+\varepsilon_i<p(r_i),
\qquad i=1,2,\ldots,
\]
and
\[
\begin{aligned}
	&\int_{R^+\setminus\bigcup_i e_i}
	\psi(p_-(kx^*(t)))\omega(t)\,dt\\
	&\quad+\sum_i\int_{e_i}
	\psi(p_-(r_i)+\varepsilon_i)\omega(t)\,dt=1.
\end{aligned}
\]
Define
\[
v^*(t)=
\begin{cases}
	(p_-(r_i)+\varepsilon_i)\omega(t),
	& t\in e_i,\\[4pt]
	p_-(kx^*(t))\omega(t),
	& \text{otherwise},
\end{cases}
\]
and let $v(t)=v^*(\sigma(t))$ and $s=0$.
Such a definition of $v^*$ is well-defined, since
the function on the right-hand side is non-increasing.
Moreover, since $v^*/\omega$ is non-increasing,
we have $\omega^{v^*}=\omega$ a.e. on $R^+$.
Consequently,
\[
P_{\psi,\omega}(v)
=\int_{R^+}
\psi\left(\frac{v^*(t)}{\omega(t)}\right)
\omega(t)\,dt=1.
\]

\textsl{Case 4.}
Suppose that
\[
P_{\psi,\omega}(p_-(kx^*)\omega)<1
<P_{\psi,\omega}(p(kx^*)\omega)
\]
and $\theta(kx)<1$.
Let $\{r_i\}$ be the set of discontinuity
points of $p$ and put
\[
e_i=\{t\in R^+:kx^*(t)=r_i\}.
\]
Choose $\varepsilon_i>0$ such that
\[
p_-(r_i)+\varepsilon_i<p(r_i),
\qquad i=1,2,\ldots,
\]
and
\[
\begin{aligned}
	\int_{R^+\setminus\bigcup_i e_i}
	\psi(p_-(kx^*(t)))\omega(t)\,dt+\sum_i\int_{e_i}
	\psi(p_-(r_i)+\varepsilon_i)\omega(t)\,dt
	=1.
\end{aligned}
\]
Define
\[
v^*(t)=
\begin{cases}
	(p_-(r_i)+\varepsilon_i)\omega(t),
	& t\in e_i,\\[4pt]
	p_-(kx^*(t))\omega(t),
	& \text{otherwise}.
\end{cases}
\]
Note that $v^*$ is well-defined since the
function on the right-hand side is non-increasing.
Moreover, since $v^*/\omega$ is non-increasing,
we have $\omega^{v^*}=\omega$ a.e. on $R^+$.
Let $v(t)=v^*(\sigma(t))$ and $s=0$.
Then
\[
P_{\psi,\omega}(v)
=\int_{R^+}
\psi\left(\frac{v^*(t)}{\omega(t)}\right)
\omega(t)\,dt=1.
\]

Let $f=L_v$. By Young's equality and the
choice of $v$, we have
\begin{align*}
	f(x)
	&=\int_{R^+}x(t)v(t)\,dt\\
	&=\frac{1}{k}\int_{R^+}
	kx^*(t)v^*(t)\,dt\\
	&=\frac{1}{k}
	\left(\rho_{\varphi,\omega}(kx)
	+P_{\psi,\omega}(v)\right)\\
	&=\frac{1+\rho_{\varphi,\omega}(kx)}{k}\\
	&=1.
\end{align*}
Since $P_{\psi,\omega}(v)=1$, we have
$\|f\|=1$. Hence $f\in\operatorname{Grad}(x)$.

Suppose that $f\in\operatorname{Grad}(y)$
for some $y\in S(\Lambda_{\varphi,\omega}^o)$.
Choose $k_y\in K(y)$.
By the Hardy--Littlewood inequality and
Young's inequality, we have
\begin{equation}
	\label{eq:exposed_orlicz_case4_inequality}
	\begin{aligned}
		1=f(y)
		&=\frac{1}{k_y}
		\int_{R^+}k_y y(t)v(t)\,dt\\
		&\leq\frac{1}{k_y}
		\int_{R^+}k_y|y(t)|v(t)\,dt\\
		&\leq\frac{1}{k_y}
		\int_{R^+}k_y y^*(t)v^*(t)\,dt\\
		&\leq\frac{1}{k_y}
		\left(\rho_{\varphi,\omega}(k_y y)
		+P_{\psi,\omega}(v)\right)\\
		&=\frac{1+\rho_{\varphi,\omega}(k_y y)}{k_y}\\
		&=\|y\|^o_{\varphi,\omega}=1.
	\end{aligned}
\end{equation}
Then equality holds throughout in
(\ref{eq:exposed_orlicz_case4_inequality}).
In particular, by Young's equality, we have
\begin{equation}
	\label{eq:exposed_orlicz_case4_young}
	p_-(k_y y^*(t))
	\leq\frac{v^*(t)}{\omega(t)}
	\leq p(k_y y^*(t))
	\quad\text{a.e. on }R^+.
\end{equation}

For a.e. $t\in e_i$, by the definition of
$v^*$ and the choice of $\varepsilon_i$,
we have
\[
p_-(kx^*(t))
<\frac{v^*(t)}{\omega(t)}
<p(kx^*(t)).
\]
If $k_y y^*(t)<kx^*(t)$, then by
(\ref{eq:exposed_orlicz_case4_young})
and the monotonicity of $p$, we have
\[
\frac{v^*(t)}{\omega(t)}
\leq p(k_y y^*(t))
\leq p_-(kx^*(t))
<\frac{v^*(t)}{\omega(t)},
\]
a contradiction.
Similarly, if $k_y y^*(t)>kx^*(t)$, then
\[
\frac{v^*(t)}{\omega(t)}
\geq p_-(k_y y^*(t))
\geq p(kx^*(t))
>\frac{v^*(t)}{\omega(t)},
\]
a contradiction.
Hence
\begin{equation}
	\label{eq:exposed_orlicz_case4_ei}
	k_y y^*(t)=kx^*(t)
	\quad\text{a.e. on }\bigcup_i e_i.
\end{equation}
For a.e. $t\in R^+\setminus\bigcup_i e_i$,
by conditions (1) and (2), we have either
$kx^*(t)=0$ or
\[
kx^*(t)\in S\setminus(A'\cup B').
\]
Moreover,
\[
\frac{v^*(t)}{\omega(t)}
=p_-(kx^*(t))=p(kx^*(t)).
\]
If $k_y y^*(t)>kx^*(t)$, then
\[
p_-(k_y y^*(t))
>p(kx^*(t))
=\frac{v^*(t)}{\omega(t)},
\]
which contradicts
(\ref{eq:exposed_orlicz_case4_young}).
If $k_y y^*(t)<kx^*(t)$, then
\[
p(k_y y^*(t))
<p_-(kx^*(t))
=\frac{v^*(t)}{\omega(t)},
\]
a contradiction again.
Therefore,
\begin{equation}
	\label{eq:exposed_orlicz_case4_complement}
	k_y y^*(t)=kx^*(t)
	\quad\text{a.e. on }
	R^+\setminus\bigcup_i e_i.
\end{equation}
By (\ref{eq:exposed_orlicz_case4_ei}) and
(\ref{eq:exposed_orlicz_case4_complement}),
we obtain
\[
k_y y^*=kx^*
\quad\text{a.e. on }R^+.
\]
By the homogeneity and rearrangement
invariance of the norm, we have
\[
k_y=\|k_y y\|^o_{\varphi,\omega}
=\|kx\|^o_{\varphi,\omega}=k.
\]
Consequently,
\begin{equation}
	\label{eq:exposed_orlicz_case4_rearrangement}
	y^*(t)=x^*(t)
	\quad\text{a.e. on }R^+.
\end{equation}

Finally, we show that $|y(t)|=x(t)$
a.e. on $R^+$.
By equality in
(\ref{eq:exposed_orlicz_case4_inequality}),
we have
\[
\int_{R^+}|y(t)|v(t)\,dt
=\int_{R^+}y^*(t)v^*(t)\,dt.
\]
By the equality condition in the
Hardy--Littlewood inequality,
\[
(|y(s)|-|y(t)|)(v(s)-v(t))\geq0
\]
for a.e. $(s,t)\in R^+\times R^+$.

By conditions (1) and (2) and the choice
of $\varepsilon_i$, two distinct values
of $kx^*$ cannot have the same selected
subgradient. Since $\omega$ is positive
and non-increasing, we have
\[
x(s)>x(t)\Longrightarrow v(s)>v(t)
\]
for a.e. $(s,t)\in R^+\times R^+$.
Consequently,
\[
(x(s)-x(t))(|y(s)|-|y(t)|)\geq0
\]
for a.e. $(s,t)\in R^+\times R^+$.
Moreover, by
(\ref{eq:exposed_orlicz_case4_rearrangement}),
$x$ and $|y|$ are equimeasurable.
Since
\[
\mu\{t\in R^+:x(t)>\lambda\}<\infty
\]
for every $\lambda>0$, it follows from
Lemma \ref{lem:correlated} that
\[
|y(t)|=x(t)
\quad\text{a.e. on }R^+.
\]

Furthermore, by equality in the first
inequality of
(\ref{eq:exposed_orlicz_case4_inequality}),
we have
\[
\int_{R^+}y(t)v(t)\,dt
=\int_{R^+}|y(t)|v(t)\,dt.
\]
Since $v(t)>0$ a.e. on $\operatorname{supp}x$,
we obtain $y=x$ a.e. on $R^+$.
Therefore, $f$ exposes $x$.

The remaining cases can be proved in a similar way.
\end{proof}

\nocite{Halperin195305}\nocite{Ryff1970449}
\section{Acknowledgement}

The authors gratelfully acknowledge financial support from China Scholarship Council and the National Natural Science Foundation of P. R. China (Nos. 11971493).

\section*{Author Contribution}
All authors have equally contributed to writing and preparing the manuscript text. All authors reviewed the results and approved the final version of the manuscript.
\section*{Data Availability} No data were used to support this study.
\section*{Conflicts of Interest} The authors declare that there is no conflict of interest regarding the publication of this paper

\bigskip

\begin{appendices}




\end{appendices}
\end{document}